\documentclass[11pt]{amsart}
\usepackage{graphicx}

\usepackage{url}
\usepackage{caption}
\usepackage{float}
\usepackage{tikz,pgfplots}
\usepackage{booktabs}
\usepackage{setspace}
\usetikzlibrary{calc,decorations.pathreplacing}
\DeclareMathAlphabet{\mathcal}{OMS}{cmsy}{m}{n}
\usepackage{mathrsfs}
\definecolor{darkred}{RGB}{145,0,0}
\definecolor{darkgreen}{RGB}{0,120,0}
\usepackage{amssymb}

\newcommand{\Rey}{\operatorname{Re}}
\usepackage{xcolor,etoolbox}
\usepackage[
    colorlinks=true,
    linkcolor=darkred,
    urlcolor=darkgreen,
    citecolor=blue
]{hyperref}

\usepackage{doi}
\usepackage{indentfirst,csquotes}

\usepackage{amssymb,amsthm,amsmath}
\usetikzlibrary{positioning,arrows.meta,decorations.pathmorphing,shapes.geometric}
\usepackage{paralist,fancyhdr}

\theoremstyle{plain}
\newtheorem{theorem}{Theorem}[section]
\newtheorem{proposition}[theorem]{Proposition}
\newtheorem{lemma}[theorem]{Lemma}
\newtheorem{corollary}[theorem]{Corollary}

\theoremstyle{remark}
\newtheorem{remark}[theorem]{Remark}
\numberwithin{equation}{section}
\usepackage{orcidlink}

\newcommand{\seqnum}[1]{\href{https://oeis.org/#1}{\rm \underline{#1}}}

\newcommand{\Imy}{\operatorname{Im}}

\newcommand{\ff}[2]{\left(#1\right)_{#2}}
\title[Zeros of Bourguet's function and its polynomial approximants]
 {Zeros of Bourguet's function and its polynomial approximants}
\author{Pang Ern Thang \orcidlink{0009-0005-3447-4188}}
\address{Department of Mathematics, National University of Singapore, 10 Lower Kent Ridge Road, Singapore 119076}
\email{thangpangern@u.nus.edu}
\author{See Hai Ong \orcidlink{0009-0006-9489-7286}}
\address{Department of Mathematics, National University of Singapore, 10 Lower Kent Ridge Road, Singapore 119076}
\email{seehai@u.nus.edu}
\begin{document}
\begin{abstract}
Let $P\left(a\right)=\gamma\left(a,1\right)$ and $Q\left(a\right)=\Gamma\left(a,1\right)$ denote the lower and upper incomplete gamma functions at $x=1$. Iterating the recurrence relation $P\left(a+1\right)=aP\left(a\right)-e^{-1}$ produces the polynomials $T_m\left(x\right)=\sum_{j=0}^{m-1}\left(x-1\right)_j$, which are partial sums of falling factorials. We prove that for every $m\ge5$, $T_m$ has exactly $m-5$ real zeros and exactly four non-real zeros, all simple, and we locate the real zeros interval by interval. The link with $P$ is the centered limit $T_m\left(m-w\right)/\Gamma\left(m-w\right)\to E_{1,1-w}\left(1\right)$, where $E$ is a two-parameter Mittag-Leffler function. Along the way, we give short, self-contained proofs of the classical results of Haskins on the real zeros of $P$, and of Gronwall and Lindhagen on the zeros of $Q$, including a new proof of Haskins' theorem in which the second derivative of $\log Q$ appears as a variance.
\end{abstract}

\maketitle

\section{Introduction}\label{sec:intro}
For $a\in\mathbb{C}$ such that $\operatorname{Re}\left(a\right)>0$, let \begin{align}\label{eqn: P and Q}
P\left(a\right)=\gamma\left(a,1\right)=\int_{0}^{1}e^{-t}t^{a-1}\;dt\quad\text{and}\quad Q\left(a\right)=\Gamma\left(a,1\right)=\int_{1}^{\infty}e^{-t}t^{a-1}\;dt
\end{align}
denote the lower and upper incomplete gamma functions respectively. So, $P+Q=\Gamma$. By considering the series expansion of $e^{-t}$, we have
\begin{equation}\label{eq:Pseries}
P\left(a\right)=\sum_{n=0}^{\infty}\frac{\left(-1\right)^n}{n!\left(a+n\right)},
\end{equation}
which continues $P$ meromorphically to $\mathbb{C}$ with simple poles at $a=0,-1,-2,\ldots$, while $Q$ is entire. Also, we retain the notation $P$ and $Q$ used by Bourguet, Haskins and Gronwall.

In 1883, Bourguet \cite{Bourguet1883CRAS,BourguetEuler1883,Bourguet1883} studied the zeros of $P$ and found real zeros in both halves of $\left(-2n,1-2n\right)$ for $n\ge3$. In his monograph on the gamma function, Godefroy \cite{Godefroy} drew attention to three questions that this work left open: (1) how the real zeros of $P$ are distributed; (2) whether $P$ has non-real zeros, and how many (Bourguet had asserted that there are four); and (3) whether $Q$ has any zeros at all. All three were settled within a few decades. Haskins \cite{Haskins1915} answered the first, Gronwall \cite{gronwall1916zeros} the second and third, and Lindhagen \cite{Lindhagen1887} had already shown, before the question was posed, where zeros of $Q$ cannot lie.

In this paper, we first aim to give short and self-contained proofs of these classical facts, with the exception of Gronwall's count of the non-real zeros of $P$, which we quote. The proof of Haskins' theorem in Section \ref{sec:concavity} is new as it rests on the observation that $\log Q$ has second derivative equal to the variance of an explicit random variable, which can be bounded by an elementary tail estimate.

Next, in Sections \ref{sec:poly}--\ref{sec:main}, we study a family of polynomials that arises when the recurrence relation
\[
P\left(a+1\right)=aP\left(a\right)-e^{-1}
\]
is iterated backwards. The iteration produces \[T_m\left(x\right)=\sum_{j=0}^{m-1}\left(x-1\right)_j\quad\text{where } (y)_0=1\text{ and } \ \left(y\right)_j=y\left(y-1\right)\cdots \left(y-j+1\right),\]
which is a partial sum of falling factorials whose coefficient triangle (after the shift $x\mapsto x+1$) is OEIS \seqnum{A176663}. Note that our combinatorial convention is in contrast to the rising-factorial (Pochhammer) convention used in \cite{DLMF}. The link with the first part is the centered limit
\[\frac{T_m\left(m-w\right)}{\Gamma\left(m-w\right)}\rightarrow \sum_{k=0}^{\infty}\frac{1}{\Gamma\left(k+1-w\right)} = E_{1,1-w}\left(1\right)= e\gamma^\ast\left(-w,1\right)=\frac{eP\left(-w\right)}{\Gamma\left(-w\right)},\]
whose zeros are exactly the negatives of the zeros of $P$. The theorems of Haskins and Gronwall therefore describe the zeros of $T_m$ lying at a bounded distance from $x=m$.

Our main result determines the number and multiplicities of the zeros of \(T_m\), and locates them in explicit intervals. 

\begin{theorem}\label{thm:main}
For every integer $m\ge5$, the polynomial $T_m$ has exactly $m-5$ real zeros and exactly four non-real zeros, and all $m-1$ of its zeros are simple. More precisely, the following hold.
\begin{enumerate}
\itemsep 0em
\item For each integer $n$ with $3\le n\le \frac{m-1}{2}$, the polynomial $T_m$ has exactly one zero in $\left(m-2n,m-2n+\frac{1}{2}\right)$ and exactly one zero in $\left(m-2n+\frac{1}{2},m-2n+1\right)$.
\item If $m$ is even, then $T_m$ has exactly one zero in $\left(0,1\right)$.
\item $T_m$ has no other real zeros.
\item If $m\ge7$, then each of the four discs
\[
\left|x-\left(m-\zeta_1^{\pm}\right)\right|<\frac{1}{10}\quad\text{and}\quad\left|x-\left(m-\zeta_2^{\pm}\right)\right|<\frac{1}{10}
\]
where $\zeta_1^{\pm}=1.7263\pm1.2381i$ and $\zeta_2^{\pm}=3.7265\pm0.5407i$, contains exactly one zero of $T_m$, and these four zeros are the non-real zeros of $T_m$.
\end{enumerate}
\end{theorem}

\subsection{Our contributions}\label{sec:contributions}
Since this paper mixes classical material with new results, we state explicitly what we claim as our own. Firstly, the classical statements we reprove are Theorem \ref{thm:pzerodistribution} (Haskins, 1915), Theorem \ref{thm:Q-infinitely-many-zeros} (Gronwall, 1916), and Theorem \ref{thm:lindhagen} (Lindhagen, 1887). Also, Gronwall's count of exactly four non-real zeros of $P$ is quoted without proof and used in Lemma \ref{lem:Fzeros}. As such, our contributions are the following.
\begin{enumerate}
\itemsep 0em
\item \emph{A new proof of Haskins' theorem.} Proposition \ref{prop:at-most-two} shows that the function $H_n=\log\left(Q/\Gamma\right)$, whose zeros are the zeros of $P$ in $I_n=\left(-2n,1-2n\right)$, is strictly concave there. The proof identifies $\left(\log Q\right)''$ with the variance of an explicit random variable and bounds it by an elementary tail estimate, giving $\left(\log Q\right)''<2$, while $\left(\log\Gamma\right)''=\psi_1>8$ on $I_n$. Concavity bounds the number of zeros by two, and Bourguet's existence argument supplies two.
\item \emph{A self-contained treatment of Bourguet's existence statement.} Proposition \ref{prop:real-zeros} proves existence by comparing $\Gamma$ and $Q$ at the single point $c_n=\frac{1}{2}-2n$, with the explicit estimate \eqref{eq:midpoint}, and excludes the remaining intervals, including the two exceptional intervals $\left(-2,-1\right)$ and $\left(-4,-3\right)$, by means of the recurrence relation in \eqref{eq:Piterate}.
\item \emph{The centered limit.} Set $F_m\left(w\right):=\frac{T_m\left(m-w\right)}{\Gamma\left(m-w\right)}$. Proposition \ref{prop:limit} shows that $F_m$ converges locally uniformly to $F$, where
\[
F\left(w\right)=E_{1,1-w}\left(1\right)=e\gamma^{\ast}\left(-w,1\right),
\]
with the superexponential error bound \eqref{eq:tail}, and Lemma \ref{lem:Fzeros} identifies the zeros of $F$ with the negatives of the zeros of $P$.
\item \emph{The exact zero count, Theorem \ref{thm:main}.} This is the main result of our paper. It combines lower bounds for the numbers of real and of non-real zeros whose sum is $\operatorname{deg}T_m=m-1$. Theorem \ref{thm:real-count} locates $m-5$ real zeros by a sign change, whose transcendental input is exactly Bourguet's inequality \eqref{eq:midpoint}, transported to the polynomial by Lemma \ref{lem:monotone}. Theorem \ref{thm:four} produces four non-real zeros for every $m\ge7$, by a Rouch\'e argument (Theorem \ref{thm:rouche}) that compares $T_m$, via the splitting identity \eqref{eq:Tsplit}, with the single polynomial $T_8$. The only numerical input is a finite computation with the Taylor coefficients of $T_8$ at two Gaussian-rational points, carried out in exact arithmetic (Lemma \ref{lem:certified}). Since $\deg T_m=m-1=\left(m-5\right)+4$, both counts are exact and every zero is simple.
\end{enumerate}

\section{Preliminaries}
\subsection{Functional equations}
\begin{proposition}\label{prop:PQ-recurrences}
The function $Q$ is entire, and for every $a\in\mathbb{C}$, \[Q\left(a\right)=\int_{0}^{\infty}\exp\left(au-e^u\right)\;du.\]
Also, as identities between meromorphic functions on $\mathbb{C}$,
\begin{equation}\label{eq:PQ}
P\left(a\right)+Q\left(a\right)=\Gamma\left(a\right),\quad
P\left(a+1\right)=aP\left(a\right)-e^{-1},\quad
Q\left(a+1\right)=aQ\left(a\right)+e^{-1}.
\end{equation}
In particular, $Q\left(a\right)>0$ for every real $a$, and $P\left(a\right)>0$ for every $a>0$.
\end{proposition}
\begin{proof}
Recall the definition of $Q$ in \eqref{eqn: P and Q}. The integral $\int_1^\infty e^{-t}t^{a-1}\; dt$ converges uniformly for $a$ in compact subsets of $\mathbb{C}$, so $Q$ is entire, and the substitution $t=e^u$ gives the second representation, whose integrand is positive when $a$ is real. The identity $P+Q=\Gamma$ holds for $\operatorname{Re}\left(a\right)>0$, hence everywhere by analytic continuation. For the recurrence relation of $P$, use \eqref{eq:Pseries} and $\frac{a}{a+n}=1-\frac{n}{a+n}$ to obtain
\begin{align*}
aP\left(a\right)&=\sum_{n=0}^\infty\frac{\left(-1\right)^n}{n!}-\sum_{n=1}^\infty\frac{\left(-1\right)^n}{\left(n-1\right)!\left(a+n\right)}\\
&=e^{-1}+\sum_{k=0}^\infty\frac{\left(-1\right)^k}{k!\left(a+1+k\right)}=e^{-1}+P\left(a+1\right).
\end{align*}
The recurrence relation for $Q$ follows by subtracting this from $\Gamma\left(a+1\right)=a\Gamma\left(a\right)$. Finally, $P\left(a\right)>0$ for $a>0$ since the integrand in \eqref{eqn: P and Q} is positive.
\end{proof}
Writing $a=x-1$ in the recurrence for $P$ in \eqref{eq:PQ} gives \[P\left(x-1\right)=\frac{P\left(x\right)+e^{-1}}{x-1}.\]
Iterating this identity leads to the polynomials $T_m$.

\begin{proposition}\label{prop:iterate}
For $m\ge1$, define
\[D_m\left(x\right):=\prod_{j=1}^m\left(x-j\right)=\left(x-1\right)_m\quad\text{and}\quad T_m\left(x\right):=\sum_{j=0}^{m-1}\left(x-1\right)_{j}.
\]
Also, set $T_0:=0$. Then, as an identity of meromorphic functions,
\begin{equation}\label{eq:Piterate}
P\left(x-m\right)=\frac{P\left(x\right)+e^{-1}T_m\left(x\right)}{D_m\left(x\right)}.
\end{equation}
Moreover, for $m\ge1$ we have the recursive identities
\begin{equation}\label{eq:Trec}
T_{m+1}\left(x\right)=T_m\left(x\right)+\left(x-1\right)_m\quad\text{and}\quad
T_m\left(x\right)=1+\left(x-1\right)T_{m-1}\left(x-1\right),
\end{equation}
and, for $0\le k\le m$, the splitting identity
\begin{equation}\label{eq:Tsplit}
T_m\left(x\right)=T_k\left(x\right)+\left(x-1\right)_kT_{m-k}\left(x-k\right).
\end{equation}
\end{proposition}
 \begin{proof}
The case $m=1$ of \eqref{eq:Piterate} is the identity above. If \eqref{eq:Piterate} holds for $m$, then, applying the case $m=1$ at $x-m$, we have
\[
P\left(x-m-1\right)=\frac{P\left(x-m\right)+e^{-1}}{x-m-1}=\frac{P\left(x\right)+e^{-1}\left(T_m\left(x\right)+D_m\left(x\right)\right)}{D_m\left(x\right)\left(x-m-1\right)}.
\]
Since $D_{m+1}\left(x\right)=D_m\left(x\right)\left(x-m-1\right)$ and $T_{m+1}=T_m+D_m$, this is simply \eqref{eq:Piterate} for $m+1$. The first identity in \eqref{eq:Trec} is the definition. As for the second, we separate the term $j=0$ and use the fact $\left(x-1\right)_j=\left(x-1\right)\left(x-2\right)_{j-1}$ for $j\ge1$, which gives
\[
T_m\left(x\right)=1+\left(x-1\right)\sum_{i=0}^{m-2}\left(\left(x-1\right)-1\right)_{i}=1+\left(x-1\right)T_{m-1}\left(x-1\right).
\]
Finally, \eqref{eq:Tsplit} follows from $\left(x-1\right)_{k+i}=\left(x-1\right)_k\left(x-1-k\right)_i$, since
\[
\sum_{j=k}^{m-1}\left(x-1\right)_j=\left(x-1\right)_k\sum_{i=0}^{m-k-1}\left(\left(x-k\right)-1\right)_i=\left(x-1\right)_kT_{m-k}\left(x-k\right).
\]
\end{proof}

The first few polynomials are
\begin{align*}
T_1\left(x\right)&=1, & T_4\left(x\right)&=x^3-5x^2+9x-4,\\
T_2\left(x\right)&=x, & T_5\left(x\right)&=x^4-9x^3+30x^2-41x+20,\\
T_3\left(x\right)&=x^2-2x+2, & T_6\left(x\right)&=x^5-14x^4+76x^3-195x^2+233x-100.
\end{align*}
In particular, $T_m$ is a monic polynomial of degree $m-1$ with integer coefficients, and the cases $m=2$ and $m=4$ of \eqref{eq:Piterate} read
\[
P\left(x-2\right)=\frac{P\left(x\right)+e^{-1}x}{\left(x-1\right)\left(x-2\right)}\quad\text{and}\quad P\left(x-4\right)=\frac{P\left(x\right)+e^{-1}\left(x^3-5x^2+9x-4\right)}{\left(x-1\right)\left(x-2\right)\left(x-3\right)\left(x-4\right)},
\]
which are the two identities used in the proof of Proposition \ref{prop:real-zeros}(a).

\subsection{Rouch\'e's and Hurwitz's theorems}\label{sec:tools}
Two classical results of complex analysis are used repeatedly below: Rouch\'e's theorem in the argument of Theorem \ref{thm:four}, and Hurwitz's theorem in Theorem \ref{thm:Tm-asymptotic} \cite[Theorem V.3.8 and \S VII.2 respectively]{Conway1978}. Throughout, zeros are counted with multiplicity, and for $a\in\mathbb{C}$ and $R>0$ we write $B\left(a;R\right):=\left\{z\in\mathbb{C}:\left|z-a\right|<R\right\}$ to denote the open ball of radius $R$ centered at $a$.

\begin{theorem}[Rouch\'e]\label{thm:rouche}
Let $G\subseteq\mathbb{C}$ be open, let $\overline{B\left(a;R\right)}\subset G$, and let $f,g$ be holomorphic on $G$. If
\[
\left|f\left(z\right)-g\left(z\right)\right|<\left|f\left(z\right)\right|\quad\text{for every }z\text{ with }\left|z-a\right|=R,
\]
then $f$ and $g$ have the same number of zeros in $B\left(a;R\right)$.
\end{theorem}

\begin{theorem}[Hurwitz]\label{thm:hurwitz}
Let $G\subseteq\mathbb{C}$ be open and let $f_n\to f$ locally uniformly on $G$, with each $f_n$ and $f$ holomorphic. Suppose $\overline{B\left(a;R\right)}\subset G$ and that $f$ has no zeros on the circle $\left|z-a\right|=R$. Then there is $n_0$ such that for every $n\ge n_0$, the functions $f_n$ and $f$ have the same number of zeros in $B\left(a;R\right)$.
\end{theorem}

In this form, Hurwitz's theorem provides some $n_0$ but no bound on it. This is exactly why Theorem \ref{thm:Tm-asymptotic}(a) is ineffective, and why Section \ref{sec:four} returns to Theorem \ref{thm:rouche} with explicit constants.

\subsection{Bourguet's real zeros}
For $n\ge1$, write $I_n:=\left(-2n,1-2n\right)$ and $c_n:=\tfrac{1}{2}-2n$ for its midpoint.
\begin{proposition}[Bourguet, 1883]\label{prop:real-zeros}
The following hold.
\begin{enumerate}
\itemsep 0em
\item Every real zero of $P$ lies in $\left(-2n,c_n\right)\cup\left(c_n,1-2n\right)$ for some integer $n\ge3$.
\item For every $n\ge3$, each of the intervals $\left(-2n,c_n\right)$ and $\left(c_n,1-2n\right)$ contains at least one zero of $P$. More precisely,
\begin{equation}\label{eq:midpoint}
\Gamma\left(c_n\right)<Q\left(c_n\right)\text{, or equivalently, }P\left(c_n\right)<0\quad \text{for all }n\ge 3.
\end{equation}
\end{enumerate}
\end{proposition}

Rather than following Bourguet's series manipulations, we give a self-contained argument.

The strategy is worth stating before the details. On an interval $I_n$ between two consecutive poles, $\Gamma$ is a large positive function that dips in the middle, while $Q$ is a positive function with no poles. Since $P=\Gamma-Q$, a zero of $P$ is a crossing point of the two, so we need only show that $\Gamma$ starts above $Q$, dips below it, and comes back above. This is indeed a matter of estimating both at one convenient point.
\begin{figure}[htbp]
\centering
\begin{tikzpicture}[>=Latex, x=1.05cm, y=0.8cm,
    curve/.style={blue, line width=0.9pt, line join=round},
    asym/.style={black, densely dashed, line width=0.4pt},
    root/.style={circle, fill=red, draw=white, line width=0.4pt, inner sep=1.5pt},
    lab/.style={font=\footnotesize}]

  \foreach \n in {1,...,8}{
    \draw[asym] (-\n,-4.4) -- (-\n,3.4);
    \node[lab, below] at (-\n,-4.4) {$-\n$};
  }

  \draw[->] (-8.75,0) -- (3.75,0) node[right] {$a$};
  \draw[->] (0,-4.6) -- (0,3.85) node[above] {$P\left(a\right)=\gamma\left(a,1\right)$};
  \foreach \k in {1,2,3}{
    \draw (\k,0.1) -- (\k,-0.1) node[lab, below] {$\k$};
  }
  \node[lab, below left] at (0,0) {$0$};
  \foreach \k in {-3,-2,-1,1,2,3}{
    \draw (0.08,\k) -- (-0.08,\k) node[lab, left] {$\k$};
  }

  \draw[curve] plot coordinates {(-8.4999,-0.038) (-8.029,-0.041) (-8.0017,-0.055) (-8,-4.4)};
  \draw[curve] plot coordinates {(-8,3.4) (-7.9975,-0.03) (-7.1867,-0.043) (-7.0247,-0.037) (-7.009,-0.024) (-7.0032,0.016) (-7.0001,3.4)};
  \draw[curve] plot coordinates {(-7,-4.4) (-6.9972,-0.116) (-6.9922,-0.071) (-6.978,-0.055) (-6.8297,-0.048) (-6.1165,-0.06) (-6.0437,-0.08) (-6.0163,-0.134) (-6.0062,-0.274) (-6.0023,-0.645) (-6.0003,-4.4)};
  \draw[curve] plot coordinates {(-5.9996,3.4) (-5.9977,0.548) (-5.9873,0.061) (-5.9698,-0.003) (-5.9282,-0.03) (-5.5975,-0.045) (-5.299,-0.038) (-5.1498,-0.014) (-5.0753,0.039) (-5.0378,0.148) (-5.019,0.366) (-5.0095,0.804) (-5.0024,3.4)};
  \draw[curve] plot coordinates {(-4.9981,-4.4) (-4.993,-1.264) (-4.9747,-0.404) (-4.9517,-0.248) (-4.9078,-0.168) (-4.8233,-0.128) (-4.6687,-0.116) (-4.3983,-0.14) (-4.2308,-0.206) (-4.1767,-0.258) (-4.1353,-0.327) (-4.1037,-0.419) (-4.0795,-0.539) (-4.0468,-0.902) (-4.0275,-1.525) (-4.0095,-4.4)};
  \draw[curve] plot coordinates {(-3.9878,3.4) (-3.9713,1.449) (-3.956,0.944) (-3.9325,0.617) (-3.896,0.405) (-3.8402,0.272) (-3.7537,0.196) (-3.6302,0.17) (-3.4618,0.209) (-3.3903,0.254) (-3.3293,0.317) (-3.2787,0.394) (-3.2358,0.491) (-3.169,0.75) (-3.1217,1.119) (-3.0875,1.642) (-3.063,2.374) (-3.0453,3.4)};
  \draw[curve] plot coordinates {(-2.9592,-4.4) (-2.9282,-2.647) (-2.9047,-2.086) (-2.8733,-1.669) (-2.8312,-1.364) (-2.7755,-1.154) (-2.7025,-1.026) (-2.6595,-0.993) (-2.613,-0.982) (-2.5582,-0.996) (-2.5037,-1.038) (-2.4522,-1.105) (-2.4045,-1.197) (-2.3237,-1.444) (-2.2585,-1.786) (-2.2075,-2.224) (-2.1665,-2.787) (-2.1337,-3.5) (-2.1073,-4.4)};
  \draw[curve] plot coordinates {(-1.8252,3.4) (-1.7795,2.868) (-1.7225,2.491) (-1.689,2.356) (-1.6525,2.258) (-1.6132,2.199) (-1.5718,2.179) (-1.5288,2.2) (-1.4862,2.261) (-1.4452,2.363) (-1.4065,2.501) (-1.338,2.88) (-1.2801,3.4)};
  \draw[curve] plot coordinates {(-0.6955,-4.4) (-0.6542,-4.109) (-0.6083,-3.897) (-0.5585,-3.766) (-0.5063,-3.722) (-0.4538,-3.766) (-0.4032,-3.897) (-0.3563,-4.109) (-0.3138,-4.4)};
  \draw[curve] plot coordinates {(0.2487,3.4) (0.2909,2.838) (0.3399,2.368) (0.3977,1.967) (0.4653,1.629) (0.5445,1.346) (0.6374,1.109) (0.7469,0.911) (0.8767,0.746) (1.0274,0.611) (1.2056,0.499) (1.4174,0.407) (1.6704,0.331) (1.9717,0.269) (2.3342,0.218) (3.2995,0.143)};

  \draw[black, densely dotted, line width=0.5pt] (-6.12,-0.32) rectangle (-4.88,0.32);

  \node[root] at (-7.9994,0) {};
  \node[root] at (-7.0044,0) {};
  \node[root] at (-5.9716,0) {};
  \node[root] at (-5.1191,0) {};
  \node[lab, red] at (-7.78,0.42) {$\alpha_4$};
  \node[lab, red] at (-7.22,0.42) {$\beta_4$};
\end{tikzpicture}
\caption{Graph of $P\left(a\right)=\gamma\left(a,1\right)$ with its real roots. Following Section~2.4, for each $n \ge 3$ we write $\alpha_n \in (-2n, c_n)$ and $\beta_n \in (c_n, 1-2n)$ for the two real roots of $P$ in $I_n = (-2n, 1-2n)$; shown here are $\alpha_4, \beta_4 \in I_4$ and (in the dotted box of Figure 2) $\alpha_3, \beta_3 \in I_3$.}
\label{fig:gamma-overview}
\end{figure}
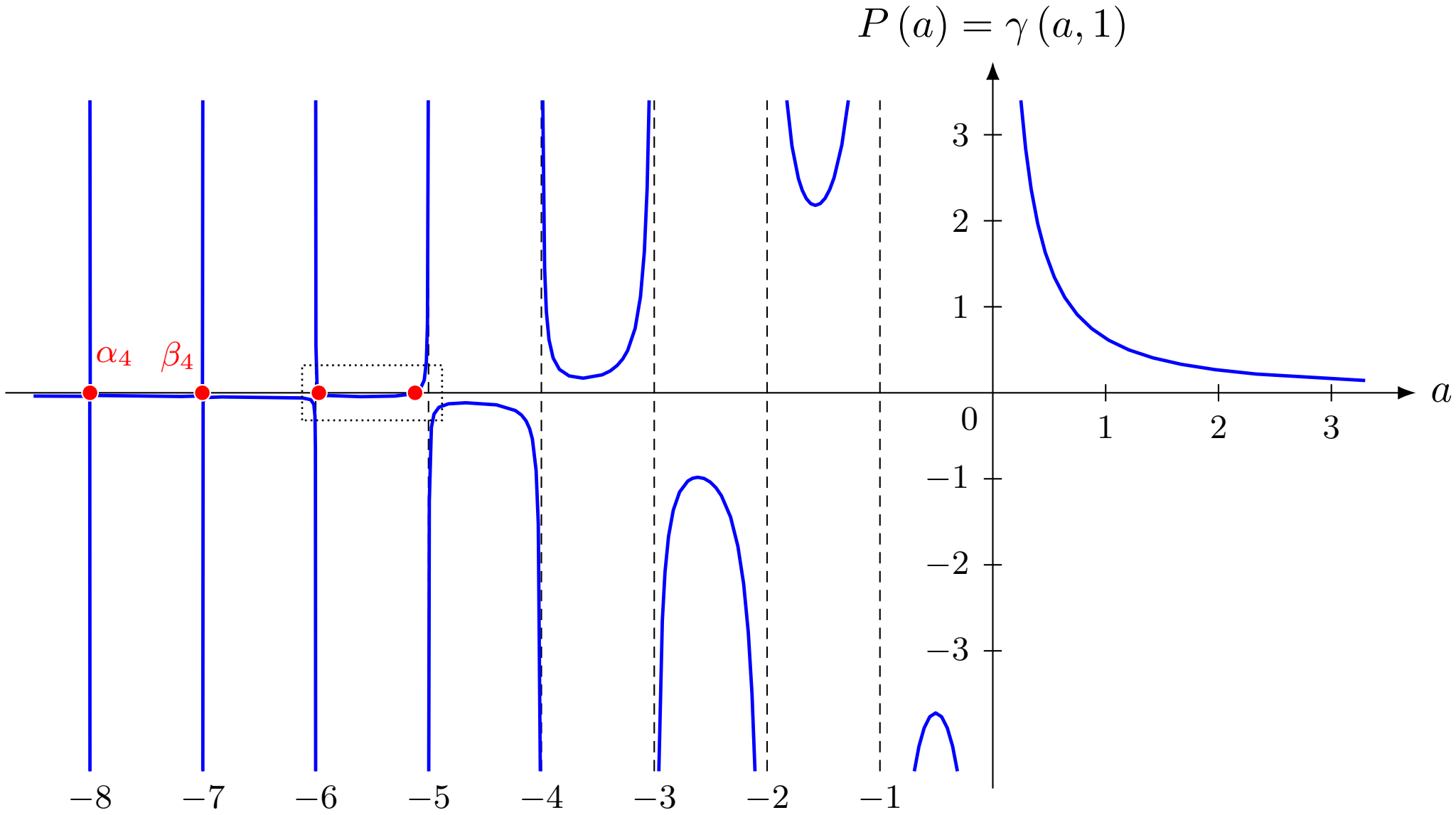

\begin{figure}[htbp]
\centering
\begin{tikzpicture}[>=Latex, x=8cm, y=20cm,
    curve/.style={blue, line width=0.9pt, line join=round},
    asym/.style={black, densely dashed, line width=0.4pt},
    root/.style={circle, fill=red, draw=white, line width=0.4pt, inner sep=1.5pt},
    lab/.style={font=\footnotesize}]

  \draw[black, line width=0.4pt] (-6.1,-0.08) rectangle (-4.9,0.08);
  \draw[asym] (-6,-0.08) -- (-6,0.08);
  \draw[asym] (-5,-0.08) -- (-5,0.08);
  \draw[->, thick] (-6.1,0) -- (-4.84,0) node[right] {$a$};
  \foreach \t in {-6,-5.5,-5}{
    \draw (\t,0.003) -- (\t,-0.003);
    \node[lab, below] at (\t,-0.08) {$\t$};
  }
  \foreach \t in {-0.05,0.05}{
    \draw (-6.1,\t) -- (-6.085,\t);
    \node[lab, left] at (-6.1,\t) {$\t$};
  }
  \draw[curve] plot coordinates {(-6.1,-0.0624) (-6.0816,-0.0656) (-6.0666,-0.0695) (-6.0543,-0.0742) (-6.0443,-0.08)};
  \draw[curve] plot coordinates {(-5.9892,0.08) (-5.983,0.0329) (-5.9787,0.0163) (-5.9733,0.0032) (-5.9665,-0.0074) (-5.958,-0.0158) (-5.9473,-0.0226) (-5.9338,-0.0279) (-5.9165,-0.0323) (-5.8948,-0.0358) (-5.8675,-0.0385) (-5.8333,-0.0407) (-5.789,-0.0424) (-5.7343,-0.0437) (-5.5975,-0.0448) (-5.5177,-0.0444) (-5.4452,-0.0434) (-5.3825,-0.0417) (-5.3285,-0.0393) (-5.2827,-0.0363) (-5.2432,-0.0324) (-5.2093,-0.0277) (-5.1803,-0.0221) (-5.1555,-0.0154) (-5.134,-0.0074) (-5.1155,0.0021) (-5.0995,0.0132) (-5.0857,0.0263) (-5.0738,0.0416) (-5.0637,0.0593) (-5.0549,0.08)};
  \node[root] at (-5.9716,0) {};
  \node[root] at (-5.1191,0) {};
  \node[lab, red, above right] at (-5.9716,-0.002) {$\alpha_3\approx-5.972$};
  \node[lab, red, above left] at (-5.1191,0.002) {$\beta_3\approx-5.119$};
\end{tikzpicture}
\caption{Zoom of the dotted box in Figure~\ref{fig:gamma-overview}: the roots $\alpha_3$ and $\beta_3$ of $P$ in $I_3=\left(-6,-5\right)$.}
\label{fig:gamma-zoom}
\end{figure}
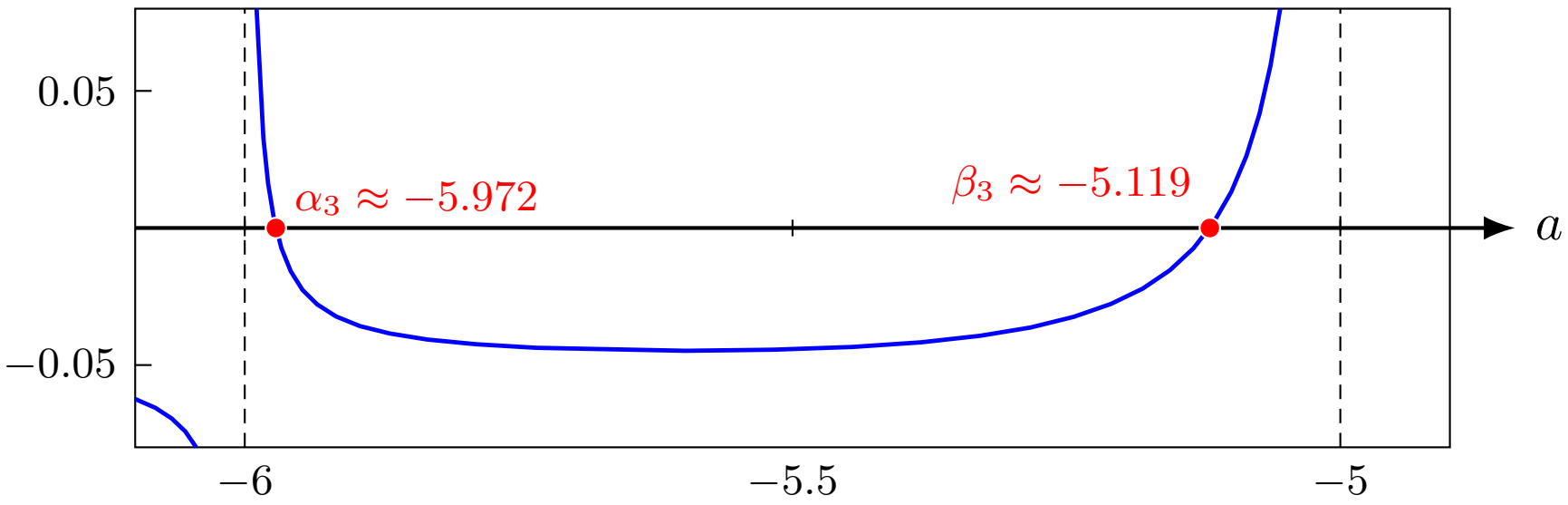

\begin{proof}[Proof of Proposition \ref{prop:real-zeros}(b)]
First, fix an integer $n\ge 3$. We check that $\Gamma>0$ on $I_n$. Applying the functional equation for the gamma function repeatedly gives
\begin{align}\label{eqn: modified functional equation for gamma}
\Gamma\left(a\right)=\frac{\Gamma\left(a+2n\right)}{a\left(a+1\right)\cdots\left(a+2n-1\right)}.
\end{align}
For $a\in I_n$, $a+2n\in\left(0,1\right)$, so the numerator is positive. Also, each of the $2n$ factors in the denominator is negative, so their product is positive too. Next, $Q>0$ everywhere by Proposition \ref{prop:PQ-recurrences}. Since $P=\Gamma-Q$, the zeros of $P$ in $I_n$ are exactly the points where $Q\left(a\right)=\Gamma\left(a\right)$, that is, the zeros of
\begin{align}\label{eqn:Hn}
H_n\left(a\right):= \log \frac{Q\left(a\right)}{\Gamma\left(a\right)}.
\end{align}
We return to \eqref{eqn: modified functional equation for gamma}. As $a\to\left(-2n\right)^{+}$, the numerator $\Gamma\left(a+2n\right)\to+\infty$ while the denominator tends to a positive constant, so $\Gamma\left(a\right)\to+\infty$. As $a\to\left(1-2n\right)^{-}$, the numerator tends to $\Gamma\left(1\right)=1$ while the denominator tends to $0^{+}$, so again $\Gamma\left(a\right)\to+\infty$. Meanwhile, $Q$ remains finite and positive. Hence, $H_n\left(a\right)\to-\infty$ at both endpoints of $I_n$.

 Discarding all of the integral beyond $t=2$ and using $e^{-t} > e^{-2}$ on $\left(1,2\right)$ yields
\[Q\left(c_n\right)=\int_{1}^{\infty}e^{-t}t^{-2n-\frac{1}{2}}\text{ }\mathrm{d}t>e^{-2}\int_{1}^{2}t^{-2n-\frac{1}{2}}\text{ }\mathrm{d}t=e^{-2}\cdot\frac{1-2^{-2n+\frac{1}{2}}}{2n-\frac{1}{2}}=:B_n.
\]
For $\Gamma\left(c_n\right)$, we use Euler's reflection formula $\Gamma\left(z\right)\Gamma\left(1-z\right)=\pi/\sin\left(\pi z\right)$ together with the half-integer formula $\Gamma\left(k+\tfrac12\right)=\left(2k\right)!\sqrt{\pi}/\left(4^{k} k!\right)$, which give
\[
g_n:=\Gamma\left(c_n\right)=\Gamma\left(\tfrac{1}{2}-2n\right)=\frac{16^n\left(2n\right)!\sqrt{\pi}}{\left(4n\right)!}.
\]

We claim $B_n>g_n$ for every $n\ge3$. First, applying the functional equation for the gamma function,
\[\frac{g_{n+1}}{g_n}=\frac{1}{\left(2n+\frac{3}{2}\right)\left(2n+\frac{1}{2}\right)}\le\frac{1}{48}
\quad\text{for }n\ge 3.
\]
On the other hand, writing $u:=2^{-2n+\frac{1}{2}}\in\left(0,1\right)$ and noting that $2^{-2\left(n+1\right)+\frac12}=\tfrac14 u$,
\[
\frac{B_{n+1}}{B_n}
=\underbrace{\frac{2n-\frac{1}{2}}{2n+\frac{3}{2}}}_{>\frac{1}{2}}
\cdot\;\frac{1-\frac{1}{4}u}{1-u}
\quad\text{and}\quad
\frac{1-\frac{1}{4}u}{1-u}=\frac{4-u}{4\left(1-u\right)}=1+\frac{3u}{4\left(1-u\right)}>1,
\]
so that $B_{n+1}/B_n>\tfrac12$. A direct computation gives $B_3 = e^{-2} \frac{1 - 2^{-11/2}}{11/2} > \frac{1}{8} \cdot \frac{31}{32} \cdot \frac{2}{11} > \frac{1}{50}$, using \(e^2 < 8\). On the other hand, $g_3 = \frac{16^3 6! \sqrt{\pi}}{12!} < \frac{2 \cdot 16^3 \cdot 6!}{12!} = \frac{128}{10395} < \frac{1}{80}$, using \(\sqrt{\pi} < 2\). Thus, $B_3>g_3$. The claim now follows by induction, since
\[
\frac{B_{n+1}}{g_{n+1}} = \frac{B_{n+1}}{B_n}\cdot\frac{B_n}{g_n}\cdot\frac{g_n}{g_{n+1}}
> \frac{1}{2}\cdot 1\cdot 48 = 24 > 1.
\]
We have shown that $Q\left(c_n\right)>B_n>g_n=\Gamma\left(c_n\right)$, which is \eqref{eq:midpoint}, so $H_n\left(c_n\right)>0$. Since $H_n$ is continuous on $I_n$, tends to $-\infty$ at both endpoints, and is positive at the interior point $c_n$, the intermediate value theorem yields at least one zero in $\left(-2n,c_n\right)$ and at least one in $\left(c_n,1-2n\right)$.
\end{proof}

\begin{proof}[Proof of Proposition \ref{prop:real-zeros}(a)]
By Proposition \ref{prop:PQ-recurrences}, we have $P>0$ on $\left(0,\infty\right)$, and the non-positive integers are poles of $P$. On each interval $\left(1-2n,2-2n\right)$ with $n\ge1$, the analogue of \eqref{eqn: modified functional equation for gamma} has an odd number of negative factors in the denominator, so $\Gamma<0$ there, while $Q>0$. Hence, $P=\Gamma-Q<0$. For $n\ge3$ the midpoint $c_n$ is not a zero, by \eqref{eq:midpoint}. It remains to exclude $I_1=\left(-2,-1\right)$ and $I_2=\left(-4,-3\right)$, and here the recurrence does the work. Let $0<x<1$. The case $m=2$ of \eqref{eq:Piterate} gives
\[P\left(x-2\right)=\frac{P\left(x\right)+x/e}{\left(x-1\right)\left(x-2\right)}>0,\]
so $P$ has no zeros on $\left(-2,-1\right)$. For $I_2$, the case $m=4$ of \eqref{eq:Piterate} gives
\[P\left(x-4\right)=\frac{P\left(x\right)+e^{-1}\left(x^3 - 5x^2 + 9x -4\right)}{\left(x-1\right)\left(x-2\right)\left(x-3\right)\left(x-4\right)},\]
whose denominator is positive. Since $e^{-t}>e^{-1}$ for $0<t<1$, we have
\[P\left(x\right) > \frac{1}{e} \int_0^1 t^{x-1} \ \mathrm{d}t = \frac{1}{ex},\]
and furthermore
\[\frac{1}{x} - \left(4 - 9x + 5x^2 - x^3\right) = \frac{\left(1-x\right)^4 + x^2\left(3-x\right)}{x} > 0.\]
Thus the numerator is positive and $P\left(x-4\right) > 0$, so $P$ has no zeros on $\left(-4,-3\right)$. Together with the positivity of $P$ on $\left(0,\infty\right)$, this proves (a).
\end{proof}

\subsection{Exactly one zero in each interval}\label{sec:concavity}
\noindent Bourguet found at least one zero in each half-interval. In 1915, Haskins showed that there is at most one, so the count is exactly one \cite{Haskins1915}. The proof below rests on the observation that the function $H_n$ as in \eqref{eqn:Hn}, whose zeros we are counting, is \emph{concave}. Concavity is a statement about a second derivative, and the second derivative of the logarithm of an integral is a variance, so the estimate we need is a probabilistic one, and it says that a certain random variable cannot be too spread out. A concave function crosses zero at most twice, and Bourguet has already given us two crossings.
\begin{theorem}[Haskins, 1915]\label{thm:pzerodistribution}
For each $n=3,4,5,\ldots$, the function $P$ has exactly one zero in $\left(-2n,-2n+\tfrac12\right)$ and exactly one in $\left(-2n+\tfrac12,-2n+1\right)$, and $P$ has no other real zeros.
\end{theorem}

Haskins' original argument uses the Budan-Fourier theorem \cite{budan1807nouvelle} together with some clever polynomial estimates. We give instead the concavity argument sketched above. Together with Proposition \ref{prop:real-zeros}, Proposition \ref{prop:at-most-two} proves Theorem \ref{thm:pzerodistribution} in full.
\begin{proposition}\label{prop:at-most-two}
For every integer $n\ge1$, the function $P$ has at most two zeros in $I_n=\left(-2n,1-2n\right)$. Consequently, for $n\ge3$ it has exactly one in each half of $I_n$.
\end{proposition}

\begin{proof}
Recall from \eqref{eqn:Hn} that the zeros of $P$ in $I_n$ are the zeros of $H_n=\log Q-\log\Gamma$. The logarithm is defined for every $n\ge 1$ because with $\theta = a+2n\in \left(0,1\right)$ in \eqref{eqn: modified functional equation for gamma}, the numerator is positive and all $2n$ denominator factors are negative, so $\Gamma\left(a\right)>0$ on $I_n$. We bound the second derivative of the two terms separately.

\emph{The $\log Q$ term.} Substituting $t=e^u$ turns $Q$ into a Laplace-type transform:
\begin{align}\label{eqn: alternative expression for Q}
Q\left(a\right)=\int_{1}^{\infty}e^{-t}t^{a-1}\text{ }\mathrm{d}t=\int_{0}^{\infty}\exp\left(au-e^u\right)\text{ }\mathrm{d}u.
\end{align}
Let $U$ be the random variable on $\left[0,\infty\right)$ with probability density function
\[
\rho_a\left(u\right):=\frac{\exp\left(au-e^u\right)}{Q\left(a\right)},
\]
which is a genuine density since it is positive and integrates to $1$. Differentiating under the integral sign once gives
\[
\frac{\mathrm{d}}{\mathrm{d}a}\log Q\left(a\right)=\int_{0}^{\infty}u\rho_a\left(u\right)\text{ }\mathrm{d}u=\mathbb{E}\left[U\right],
\]
and differentiating again,
\[
\frac{\mathrm{d}^2}{\mathrm{d}a^2}\log Q\left(a\right)=\int_0^\infty u^2\rho_a\left(u\right)\text{ }\mathrm{d}u-\left(\int_0^\infty u\rho_a\left(u\right)\text{ }\mathrm{d}u\right)^{2}
=\operatorname{Var}\left(U\right).
\]
To bound this variance, consider the tail (or survivor) function
\[
S_a\left(u\right):=\int_{u}^{\infty}\rho_a\left(v\right)\text{ }\mathrm{d}v
=\frac{1}{Q\left(a\right)}\int_{0}^{\infty}\exp\left(a\left(u+v\right)-e^{u+v}\right)\text{ }\mathrm{d}v,
\]
where the second expression comes from the substitution $v\mapsto u+v$. Since $e^v\ge1$ and $e^u-1\ge u$, we have, for all $u,v\ge 0$ and all $a<1$,
\[
\frac{\exp\left(a\left(u+v\right)-e^{u+v}\right)}{\exp\left(av-e^v\right)}
=\exp\left(au-e^v\left(e^u-1\right)\right)
\le \exp\left(au-u\right)=e^{-u\left(1-a\right)}.
\]
Multiplying through by $\exp\left(av-e^v\right)$ and integrating over $v\in\left[0,\infty\right)$ yields the tail bound $S_a\left(u\right)\le e^{-u\left(1-a\right)}$. Since the integrand is non-negative, the order of integration in $\int_{0}^{\infty}\int_{u}^{\infty}$ may be exchanged, which gives the standard identity $\mathbb{E}\left[U^{2}\right]=2\int_{0}^{\infty}uS_{a}\left(u\right)\text{ }\mathrm{d}u$. As such,
\[
\operatorname{Var}\left(U\right)\le\mathbb{E}\left[U^{2}\right]
=2\int_{0}^{\infty}uS_{a}\left(u\right)\text{ }\mathrm{d}u
\le 2\int_{0}^{\infty}ue^{-\left(1-a\right)u}\text{ }\mathrm{d}u=\frac{2}{\left(1-a\right)^{2}}<2,
\]
where the last inequality holds because $a<0$ on $I_n$.

\emph{The $\log\Gamma$ term.} On $I_n$ we know from the proof of Proposition \ref{prop:real-zeros} that $\Gamma>0$, so $\log\Gamma$ is defined there, and its second derivative is the trigamma function $\psi_1=\left(\log\Gamma\right)''$. For $x>0$ this has the series representation
\[
\psi_1\left(x\right)=\sum_{k=0}^{\infty}\frac{1}{\left(x+k\right)^2},
\]
and for other values of $x$, it is computed from the recurrence relation $\psi_1\left(x+1\right)=\psi_1\left(x\right)-1/x^2$; see \cite[\S5.15]{DLMF}. Set $\theta:=a+2n\in\left(0,1\right)$. Applying that recurrence relation successively $2n$ times gives
\begin{align}\label{eqn:psi-sum}
\psi_1\left(a\right)=\psi_1\left(\theta\right)+\sum_{j=0}^{2n-1}\frac{1}{\left(a+j\right)^2}.
\end{align}
Every term on the right is positive. Keeping only $\psi_1\left(\theta\right)>1/\theta^{2}$ and the final term of the sum, which is $1/\left(a+2n-1\right)^2=1/\left(1-\theta\right)^2$, and then applying the AM--GM inequality, we have
\[\psi_1\left(a\right)>\frac{1}{\theta^2}+\frac{1}{\left(1-\theta\right)^2}\ge\frac{2}{\theta\left(1-\theta\right)}\ge 8,
\]
since $\theta\left(1-\theta\right)\le\tfrac14$ for $\theta\in\left(0,1\right)$.

\emph{Combining.} For every $a\in I_n$,
\[
H_n''\left(a\right)=\frac{\mathrm{d}^2}{\mathrm{d}a^2}\log Q\left(a\right)-\psi_1\left(a\right)<2-8<0,
\]
so $H_n$ is strictly concave on $I_n$. A strictly concave function has at most two zeros: if it had three, Rolle's theorem would give two distinct points where $H_n'$ vanishes, contradicting the fact that $H_n'$ is strictly decreasing. Hence $P$ has at most two zeros in $I_n$, and for $n\ge3$, Proposition \ref{prop:real-zeros} supplies at least one in each half, so there is exactly one in each.
\end{proof}

For $n \ge 3$, we may therefore write $\alpha_n\in\left(-2n,c_n\right)$ and $\beta_n\in\left(c_n,1-2n\right)$ for the two zeros of $P$ in $I_n$. Each interval has a pole of $P$ at one end, namely $-2n$ and $1-2n$ respectively.
\begin{corollary}\label{cor:simple}
For $n\ge3$, the zeros $\alpha_n$ and $\beta_n$ are simple.
\end{corollary}

\begin{proof}
On $I_n$, we have $P=\Gamma\left(1-e^{H_n}\right)$, so at a zero $a_0$ of $P$, we get $P'\left(a_0\right)=-\Gamma\left(a_0\right)H_n'\left(a_0\right)$. If $H_n'\left(a_0\right)=0$, strict concavity would make $a_0$ the unique maximum of $H_n$ on $I_n$, with $H_n<0$ elsewhere, contradicting the existence of a second zero.
\end{proof}

This settles Godefroy's first question completely. His second question was answered by Gronwall in 1916, who proved that $P$ has exactly four non-real zeros \cite{gronwall1916zeros}, vindicating Bourguet's claim. That proof is considerably more involved, and we refer the interested reader to \cite{gronwall1916zeros} for the details. Numerically, the four zeros are
\begin{align}\label{eq:Pcomplex}
-1.726\pm1.238i\quad\text{and}\quad  -3.726\pm0.541i,
\end{align}
first computed by Franklin \cite{Franklin1919}. They are the points at $x=1$ on the complex trajectories which leave the real axis at the double zeros $\left(a_1^{\ast},x_1^{\ast}\right)$ and $\left(a_2^{\ast},x_2^{\ast}\right)$ of $\gamma^{\ast}\left(a,x\right)$ tabulated in \cite[Table 8.13.1]{DLMF}; see also \cite{Kolbig1972}.

\subsection{Godefroy's third question}\label{sec:third}
\noindent The third question on whether $Q$ has any zeros has a startling answer: it has infinitely many, and a zero-free region for them was found before anyone knew they existed. The proof of infinitude is a short consequence of a deep theorem of Picard once one notices that the recurrence for $Q$ converts zeros of $Q$ into solutions of $Q\left(w\right)=e^{-1}$. If there were finitely many of the former, there would be finitely many of the latter, and an entire function is not allowed two such exceptional values. Excluding them from a half-plane, by contrast, needs nothing but a decreasing function and a sine wave.

We first quote the corollary of the Great Picard theorem that we need, in the form given by Conway \cite[Corollary XII.4.4]{Conway1978}. Recall that a function is \emph{entire} if it is differentiable at every point of the complex plane, and \emph{transcendental} if it is entire but not a polynomial.

\begin{proposition}\label{prop:picard}
If $f$ is an entire function that is not a polynomial, then, with at most one exception, every complex value is assumed by $f$ infinitely often.
\end{proposition}

\begin{proof}
Apply Picard's great theorem to the essential singularity\footnote{A removable singularity would make $f$ bounded, hence constant by Liouville's theorem. On the other hand, a pole would make $f$ a polynomial. Both contradict the hypothesis, so the singularity is essential.} of $f\left(1/z\right)$ at $z=0$. 
\end{proof}

We present what is essentially the second of the two proofs of infinitude supplied by Gronwall in \cite{gronwall1916zeros}.

\begin{theorem}[Gronwall, 1916]\label{thm:Q-infinitely-many-zeros}
$Q$ has infinitely many zeros.
\end{theorem}

\begin{proof}
Recall from \eqref{eqn: alternative expression for Q} that $Q$ can be expressed as \[Q\left(z\right)=\int_0^\infty \exp\left(zu-e^u\right)\text{ }\mathrm{d}u,\] and this integral converges uniformly on compact subsets of $\mathbb{C}$, so $Q$ is entire. By Proposition \ref{prop:PQ-recurrences}, which holds for complex arguments,
\begin{equation}\label{eq:Qrecurrence}
Q\left(z+1\right) = zQ\left(z\right) + e^{-1}.
\end{equation}
Next, note that $Q$ is not a polynomial. If it were a polynomial of degree $d\ge1$, the left side of \eqref{eq:Qrecurrence} would have degree $d$ while the right side would have degree $d+1$. Also, if $Q$ were a constant $c$, then \eqref{eq:Qrecurrence} implies $c = cz+e^{-1}$ for every $z$, forcing $c=0$, and then $0=e^{-1}$. Either way, we reach a contradiction, so $Q$ is transcendental entire.

We now consider \eqref{eq:Qrecurrence}. For any $z$,
\[Q\left(z+1\right)=e^{-1}
\quad\text{if and only if}\quad
zQ\left(z\right)=0
\quad\text{if and only if}\quad
z = 0 \text{ or } Q\left(z\right)=0.
\]
Thus, the solutions of $Q\left(w\right)=e^{-1}$ are exactly the numbers $w=1$ and $w=z+1$ with $Q\left(z\right)=0$. In particular, if $Q$ had only finitely many zeros, then $Q$ would take the value $e^{-1}$ only finitely often as well, and then both $0$ and $e^{-1}$ would be assumed finitely often, contradicting Proposition \ref{prop:picard}.
\end{proof}

Nearly thirty years before Gronwall showed that these zeros exist, Lindhagen had already shown where they cannot be \cite{Lindhagen1887}: every one of them lies strictly to the right of the line $\Rey\left(z\right)=1$.

\begin{theorem}[Lindhagen, 1887]\label{thm:lindhagen}
We have $Q\left(z\right)=\Gamma\left(z,1\right)\ne 0$ whenever $\Rey\left(z\right)\le 1$.
\end{theorem}

The proof is elementary, and works by pairing successive positive and negative half-periods of a sine wave against a decreasing function.

\begin{proof}
Write $z=x+iy$, so that
\[
Q\left(x+iy\right)=\int_0^\infty \exp\left(\left(x+iy\right)u-e^u\right)\text{ }\mathrm{d}u=\int_0^\infty f_x\left(u\right)e^{iyu}\text{ }\mathrm{d}u,
\]
where $f_x\left(u\right):=\exp\left(xu-e^u\right)$. Suppose $\Rey\left(z\right)\le 1$, so $x\le 1$. Then $f_x'\left(u\right)=\left(x-e^u\right)f_x\left(u\right)$, and since $e^u>1\ge x$ for $u>0$, the function $f_x$ is positive and strictly decreasing on $\left[0,\infty\right)$. There are three cases to consider.
\begin{itemize}
    \itemsep 0em
    \item \textbf{Case 1:} If $y>0$, we split the range of integration into half-periods of $\sin\left(yu\right)$ and pair them off. Since \[\sin\left(y\left(u+\frac{\pi}{y}\right)\right)=-\sin\left(yu\right),\] we have
\begin{align*}
\operatorname{Im} Q\left(x+iy\right)
&= \int_0^\infty f_x\left(u\right)\sin\left(yu\right)\text{ }\mathrm{d}u\\
&= \sum_{\ell=0}^\infty \int_{2\ell\pi/y}^{\left(2\ell+1\right)\pi/y}
\left[f_x\left(u\right) - f_x\left(u+\frac{\pi}{y}\right)\right]\sin\left(yu\right)\text{ }\mathrm{d}u.
\end{align*}
On each interval of integration, $\sin\left(yu\right)\ge0$, and $f_x\left(u\right)-f_x\left(u+\tfrac{\pi}{y}\right)>0$ because $f_x$ is strictly decreasing. So every term is positive, giving $\operatorname{Im} Q\left(x+iy\right)>0$. In particular, $x+iy$ is not a zero.
\item \textbf{Case 2:} If $y<0$, note that $f_x$ is real-valued, so that
\[
\overline{Q\left(x+iy\right)}=\int_0^\infty f_x\left(u\right)e^{-iyu}\text{ }\mathrm{d}u=Q\left(x-iy\right).
\]
Applying the previous case to $x-iy$, which has positive imaginary part, gives $\operatorname{Im}Q\left(x-iy\right)>0$ and hence $\operatorname{Im}Q\left(x+iy\right)<0$.
\item \textbf{Case 3:} Finally, if $y=0$, then \[Q\left(z\right)=\int_0^\infty f_x\left(u\right)\text{ }\mathrm{d}u>0\] because the integrand is positive.
\end{itemize}
This concludes the proof.
\end{proof}

The finer question of how the zeros of $Q$ are distributed as one moves off to infinity was investigated by Jensen and published posthumously by Rasch \cite{Rasch1927}.

\section{Partial sums of falling factorials}\label{sec:poly}
\subsection{Some algebraic properties}

By Proposition \ref{prop:iterate}, $T_m$ is a monic polynomial of degree $m-1$ with integer coefficients. It is convenient to remove the shift. Define
\[
R_n\left(y\right):=\sum_{j=0}^n\left(y\right)_{j}\quad\text{so that}\quad T_m\left(x\right)=R_{m-1}\left(x-1\right).
\]
The coefficient triangle of $R_n$ is OEIS \seqnum{A176663}. Let $s\left(j,k\right)$ denote the signed Stirling number of the first kind. Then, $\left(y\right)_{j}=\sum_{k=0}^{j}s\left(j,k\right)y^k$, so
\[
R_n\left(y\right)=\sum_{k=0}^{n}\left(\sum_{j=k}^{n}s\left(j,k\right)\right)y^k,
\]
which is the coefficient formula recorded in \seqnum{A176663}.

\subsection{Special integer values}
Let $r\ge1$ be an integer and $m\ge r$. Since $\left(r-1\right)_j=0$ for $j\ge r$,
\[
T_m\left(r\right)=\sum_{j=0}^{r-1}\left(r-1\right)_j=\left(r-1\right)!\sum_{k=0}^{r-1}\frac{1}{k!}.
\]
Thus, the value stabilizes once $m\ge r$. For $r\ge2$, the tail $\sum_{k\ge r}\left(r-1\right)!/k!$ lies in $\left(0,1\right)$, so
\begin{equation}\label{eq:intvalues}
T_m\left(r\right)=\left\lfloor e\left(r-1\right)!\right\rfloor\quad\text{for all }m\ge r \ge 2,
\end{equation}
which counts the permutations of all subsets of an \((r-1)\)-element set. This appears in \seqnum{A000522}. Also, note that $T_m\left(1\right)=1$. At $x=0$,
\[T_m\left(0\right)=\sum_{j=0}^{m-1}\left(-1\right)^jj!,
\]
which is the sequence of alternating sums of factorials (\seqnum{A058006}).

\subsection{The centered limit}\label{sec:limit}
\begin{figure}[htbp]
\centering
\begin{tikzpicture}[>=Latex, x=1.26cm, y=1.26cm,
    reline/.style={blue, line width=0.8pt, line join=round},
    imline/.style={cyan, line width=0.8pt, line join=round},
    modline/.style={black, dashed, line width=0.3pt, line join=round},
    root/.style={circle, fill=red, draw=white, line width=0.4pt, inner sep=1.5pt},
    pole/.style={circle, fill=green!50!black, draw=white, line width=0.4pt, inner sep=2.2pt},
    lab/.style={font=\footnotesize}]

  \draw[black, line width=0.4pt] (-8.2,-2.2) rectangle (2,2.2);
  \draw[->] (-8.2,0) -- (2,0) node[right] {$\operatorname{Re}\left(a\right)$};
  \draw[->] (0,-2.2) -- (0,2.2) node[above] {$\operatorname{Im}\left(a\right)$};
  \foreach \k in {-8,...,2}{
    \draw[black] (\k,-2.2) -- (\k,-2.12);
    \node[lab, below] at (\k,-2.2) {$\k$};
  }
  \foreach \k in {-2,...,2}{
    \draw[black] (-8.2,\k) -- (-8.12,\k);
    \node[lab, left] at (-8.2,\k) {$\k$};
  }

  \begin{scope}
    \clip (-8.5,-2.2) rectangle (2.5,2.2);
  \draw[modline] (-5.991,0) -- (-6.01,0.018) -- (-6.027,0) -- (-6.011,-0.018) -- (-5.992,-0.006) -- cycle;
  \draw[modline] (-1.589,2.198) -- (-1.552,2.042) -- (-1.428,1.662) -- (-1.397,1.446) -- (-1.408,1.322) -- (-1.442,1.214) -- (-1.501,1.122) -- (-1.578,1.054) -- (-1.73,1.002) -- (-1.898,1.026) -- (-2.064,1.122) -- (-2.338,1.383) -- (-2.462,1.472) -- (-2.626,1.522) -- (-2.798,1.503) -- (-2.894,1.463) -- (-2.986,1.402) -- (-3.138,1.23) -- (-3.232,1.03) -- (-3.385,0.522) -- (-3.466,0.386) -- (-3.562,0.294) -- (-3.646,0.256) -- (-3.734,0.25) -- (-4.138,0.369) -- (-4.258,0.381) -- (-4.37,0.37) -- (-4.942,0.16) -- (-5.022,0.088) -- (-5.048,0) -- (-5.022,-0.088) -- (-4.942,-0.16) -- (-4.37,-0.37) -- (-4.258,-0.381) -- (-4.138,-0.369) -- (-3.734,-0.25) -- (-3.646,-0.256) -- (-3.562,-0.294) -- (-3.466,-0.386) -- (-3.385,-0.522) -- (-3.232,-1.03) -- (-3.138,-1.23) -- (-2.986,-1.402) -- (-2.894,-1.463) -- (-2.798,-1.503) -- (-2.626,-1.522) -- (-2.462,-1.472) -- (-2.338,-1.383) -- (-2.064,-1.122) -- (-1.898,-1.026) -- (-1.73,-1.002) -- (-1.578,-1.054) -- (-1.501,-1.122) -- (-1.442,-1.214) -- (-1.408,-1.322) -- (-1.397,-1.446) -- (-1.428,-1.662) -- (-1.552,-2.042) -- (-1.589,-2.198);
  \draw[modline] (-4.966,0) -- (-4.994,0.028) -- (-5.021,0) -- (-4.998,-0.027) -- (-4.966,-0.005) -- cycle;
  \draw[modline] (-3.865,0) -- (-3.875,0.046) -- (-3.906,0.089) -- (-4.002,0.127) -- (-4.097,0.094) -- (-4.128,0.054) -- (-4.14,0.006) -- (-4.133,-0.042) -- (-4.105,-0.086) -- (-4.014,-0.127) -- (-3.912,-0.094) -- (-3.879,-0.054) -- (-3.865,-0.006) -- cycle;
  \draw[modline] (1.732,0) -- (1.702,0.318) -- (1.611,0.622) -- (1.466,0.902) -- (1.27,1.148) -- (1.03,1.351) -- (0.758,1.502) -- (0.462,1.596) -- (0.154,1.628) -- (-0.186,1.588) -- (-0.514,1.47) -- (-0.778,1.311) -- (-1.278,0.93) -- (-1.538,0.797) -- (-1.786,0.743) -- (-2.398,0.708) -- (-2.59,0.662) -- (-2.778,0.588) -- (-3.002,0.461) -- (-3.178,0.312) -- (-3.292,0.15) -- (-3.33,0) -- (-3.292,-0.15) -- (-3.178,-0.312) -- (-3.002,-0.461) -- (-2.778,-0.588) -- (-2.59,-0.662) -- (-2.398,-0.708) -- (-1.786,-0.743) -- (-1.538,-0.797) -- (-1.278,-0.93) -- (-0.778,-1.311) -- (-0.514,-1.47) -- (-0.186,-1.588) -- (0.154,-1.628) -- (0.458,-1.597) -- (0.754,-1.504) -- (1.026,-1.354) -- (1.268,-1.15) -- (1.463,-0.906) -- (1.61,-0.626) -- (1.701,-0.322) -- (1.732,-0.006) -- cycle;
  \draw[modline] (-3.959,0) -- (-3.97,0.029) -- (-3.998,0.041) -- (-4.029,0.03) -- (-4.042,0.003) -- (-4.033,-0.026) -- (-4.006,-0.041) -- (-3.974,-0.032) -- (-3.959,-0.006) -- cycle;
  \draw[modline] (-2.672,0) -- (-2.696,0.054) -- (-2.77,0.118) -- (-2.85,0.157) -- (-2.934,0.171) -- (-3.01,0.16) -- (-3.074,0.125) -- (-3.117,0.07) -- (-3.133,0.006) -- (-3.121,-0.062) -- (-3.082,-0.117) -- (-3.022,-0.156) -- (-2.946,-0.171) -- (-2.862,-0.16) -- (-2.782,-0.125) -- (-2.703,-0.062) -- (-2.672,-0.006) -- cycle;
  \draw[modline] (0.693,0) -- (0.676,0.158) -- (0.625,0.31) -- (0.541,0.45) -- (0.43,0.569) -- (0.294,0.664) -- (0.142,0.732) -- (-0.026,0.773) -- (-0.21,0.786) -- (-0.47,0.765) -- (-0.786,0.7) -- (-1.57,0.438) -- (-1.982,0.397) -- (-2.134,0.363) -- (-2.262,0.305) -- (-2.383,0.218) -- (-2.509,0.086) -- (-2.551,0) -- (-2.509,-0.086) -- (-2.383,-0.218) -- (-2.262,-0.305) -- (-2.134,-0.363) -- (-1.982,-0.397) -- (-1.57,-0.438) -- (-0.79,-0.699) -- (-0.474,-0.765) -- (-0.214,-0.786) -- (-0.03,-0.773) -- (0.138,-0.733) -- (0.291,-0.666) -- (0.426,-0.572) -- (0.538,-0.454) -- (0.621,-0.318) -- (0.674,-0.166) -- (0.693,-0.006) -- cycle;
  \draw[modline] (-3.987,0) -- (-3.998,0.013) -- (-4.012,0.006) -- (-4.006,-0.012) -- (-3.988,-0.006) -- cycle;
  \draw[modline] (-2.941,0) -- (-2.954,0.034) -- (-2.99,0.053) -- (-3.03,0.04) -- (-3.048,0.006) -- (-3.038,-0.031) -- (-3.002,-0.052) -- (-2.962,-0.042) -- (-2.942,-0.006) -- cycle;
  \draw[modline] (-1.808,0) -- (-1.822,0.058) -- (-1.858,0.106) -- (-1.914,0.14) -- (-1.978,0.153) -- (-2.042,0.143) -- (-2.094,0.113) -- (-2.131,0.066) -- (-2.147,0.006) -- (-2.137,-0.054) -- (-2.102,-0.106) -- (-2.05,-0.14) -- (-1.99,-0.153) -- (-1.926,-0.145) -- (-1.866,-0.113) -- (-1.824,-0.062) -- (-1.808,-0.006) -- cycle;
  \draw[modline] (0.265,0) -- (0.24,0.118) -- (0.166,0.22) -- (0.054,0.286) -- (-0.078,0.308) -- (-0.202,0.292) -- (-0.506,0.203) -- (-0.59,0.212) -- (-0.858,0.285) -- (-1.042,0.277) -- (-1.146,0.235) -- (-1.228,0.17) -- (-1.285,0.086) -- (-1.303,0) -- (-1.285,-0.086) -- (-1.228,-0.17) -- (-1.146,-0.235) -- (-1.042,-0.277) -- (-0.858,-0.285) -- (-0.59,-0.212) -- (-0.506,-0.203) -- (-0.202,-0.292) -- (-0.078,-0.308) -- (0.054,-0.286) -- (0.162,-0.224) -- (0.236,-0.126) -- (0.265,-0.006) -- cycle;
  \draw[modline] (-2.983,0) -- (-2.998,0.017) -- (-3.016,0) -- (-3.002,-0.017) -- (-2.984,-0.006) -- cycle;
  \draw[modline] (-1.948,0) -- (-1.961,0.034) -- (-1.994,0.05) -- (-2.03,0.039) -- (-2.048,0.006) -- (-2.038,-0.03) -- (-2.006,-0.049) -- (-1.966,-0.038) -- (-1.948,-0.006) -- cycle;
  \draw[modline] (-0.892,0) -- (-0.922,0.07) -- (-0.99,0.099) -- (-1.062,0.074) -- (-1.096,0.006) -- (-1.07,-0.066) -- (-1.002,-0.099) -- (-0.927,-0.074) -- (-0.892,-0.006) -- cycle;
  \draw[modline] (0.093,0) -- (0.064,0.07) -- (-0.006,0.1) -- (-0.081,0.07) -- (-0.11,0) -- (-0.081,-0.07) -- (-0.01,-0.1) -- (0.06,-0.074) -- (0.093,-0.006) -- cycle;
  \draw[reline] (-5.972,0) -- (-5.982,0.014) -- (-5.999,0.006) -- (-5.994,-0.012) -- (-5.973,-0.006) -- cycle;
  \draw[reline] (-5,0) -- (-5.018,0.042) -- (-5.058,0.058) -- (-5.101,0.042) -- (-5.119,0) -- (-5.102,-0.041) -- (-5.062,-0.058) -- (-5.022,-0.045) -- (-5,-0.006) -- cycle;
  \draw[reline] (-3,0) -- (-3.014,0.089) -- (-3.054,0.176) -- (-3.122,0.267) -- (-3.21,0.353) -- (-3.318,0.435) -- (-3.43,0.499) -- (-3.534,0.536) -- (-3.634,0.55) -- (-3.718,0.543) -- (-3.794,0.516) -- (-3.858,0.473) -- (-3.914,0.411) -- (-3.953,0.338) -- (-3.979,0.254) -- (-4,0.026) -- (-3.985,-0.226) -- (-3.962,-0.315) -- (-3.926,-0.392) -- (-3.874,-0.458) -- (-3.81,-0.507) -- (-3.734,-0.539) -- (-3.654,-0.55) -- (-3.554,-0.541) -- (-3.45,-0.508) -- (-3.338,-0.448) -- (-3.226,-0.367) -- (-3.13,-0.276) -- (-3.058,-0.182) -- (-3.014,-0.089) -- (-3,-0.006) -- cycle;
  \draw[reline] (-1,0) -- (-1.011,0.142) -- (-1.046,0.307) -- (-1.114,0.531) -- (-1.19,0.726) -- (-1.262,0.868) -- (-1.338,0.984) -- (-1.422,1.081) -- (-1.514,1.157) -- (-1.622,1.214) -- (-1.734,1.239) -- (-1.842,1.229) -- (-1.938,1.186) -- (-2.016,1.114) -- (-2.073,1.018) -- (-2.108,0.898) -- (-2.12,0.758) -- (-2.103,0.554) -- (-2.015,0.154) -- (-2,0) -- (-2.015,-0.15) -- (-2.107,-0.582) -- (-2.119,-0.714) -- (-2.117,-0.834) -- (-2.097,-0.946) -- (-2.062,-1.042) -- (-2.01,-1.122) -- (-1.942,-1.184) -- (-1.878,-1.218) -- (-1.806,-1.236) -- (-1.73,-1.238) -- (-1.65,-1.223) -- (-1.57,-1.191) -- (-1.494,-1.143) -- (-1.422,-1.081) -- (-1.354,-1.005) -- (-1.23,-0.81) -- (-1.122,-0.554) -- (-1.03,-0.242) -- (-1.008,-0.118) -- (-1,-0.006) -- cycle;
  \draw[reline] (0.738,2.198) -- (0.646,1.778) -- (0.531,1.39) -- (0.375,0.982) -- (0.066,0.306) -- (0.016,0.142) -- (0,0) -- (0.016,-0.142) -- (0.066,-0.306) -- (0.375,-0.982) -- (0.531,-1.39) -- (0.646,-1.778) -- (0.738,-2.198);
  \draw[imline] (-6.83,0) -- (-6.844,0.07) -- (-6.88,0.126) -- (-6.938,0.166) -- (-7.006,0.18) -- (-7.077,0.166) -- (-7.135,0.126) -- (-7.173,0.07) -- (-7.187,0) -- (-7.173,-0.07) -- (-7.135,-0.126) -- (-7.078,-0.165) -- (-7.01,-0.18) -- (-6.942,-0.167) -- (-6.884,-0.13) -- (-6.845,-0.074) -- (-6.83,-0.006) -- cycle;
  \draw[imline] (-4.669,0) -- (-4.678,0.114) -- (-4.706,0.226) -- (-4.752,0.33) -- (-4.814,0.423) -- (-4.89,0.5) -- (-4.974,0.556) -- (-5.066,0.592) -- (-5.166,0.606) -- (-5.266,0.598) -- (-5.358,0.567) -- (-5.442,0.515) -- (-5.508,0.446) -- (-5.552,0.37) -- (-5.579,0.282) -- (-5.593,0.178) -- (-5.597,0.026) -- (-5.585,-0.254) -- (-5.561,-0.346) -- (-5.522,-0.426) -- (-5.462,-0.498) -- (-5.382,-0.555) -- (-5.29,-0.592) -- (-5.194,-0.606) -- (-5.09,-0.597) -- (-4.994,-0.566) -- (-4.906,-0.513) -- (-4.826,-0.438) -- (-4.761,-0.346) -- (-4.71,-0.238) -- (-4.679,-0.122) -- (-4.669,-0.006) -- cycle;
  \draw[imline] (-2.613,0) -- (-2.622,0.15) -- (-2.65,0.302) -- (-2.697,0.462) -- (-2.76,0.618) -- (-2.834,0.761) -- (-2.918,0.886) -- (-3.006,0.986) -- (-3.102,1.065) -- (-3.214,1.126) -- (-3.33,1.158) -- (-3.446,1.161) -- (-3.552,1.134) -- (-3.642,1.079) -- (-3.709,1.002) -- (-3.749,0.906) -- (-3.763,0.79) -- (-3.745,0.622) -- (-3.649,0.21) -- (-3.63,0) -- (-3.652,-0.23) -- (-3.753,-0.67) -- (-3.762,-0.83) -- (-3.747,-0.914) -- (-3.718,-0.986) -- (-3.674,-1.048) -- (-3.618,-1.098) -- (-3.55,-1.135) -- (-3.47,-1.158) -- (-3.386,-1.163) -- (-3.298,-1.152) -- (-3.214,-1.126) -- (-3.13,-1.083) -- (-3.05,-1.026) -- (-2.974,-0.953) -- (-2.902,-0.865) -- (-2.834,-0.761) -- (-2.714,-0.509) -- (-2.638,-0.25) -- (-2.613,-0.006) -- cycle;
  \draw[imline] (-0.506,0) -- (-0.525,0.522) -- (-0.55,0.721) -- (-0.588,0.898) -- (-0.642,1.064) -- (-0.71,1.209) -- (-0.794,1.34) -- (-0.894,1.453) -- (-1.03,1.557) -- (-1.174,1.621) -- (-1.322,1.644) -- (-1.462,1.621) -- (-1.522,1.594) -- (-1.578,1.556) -- (-1.662,1.456) -- (-1.712,1.326) -- (-1.73,1.162) -- (-1.708,0.922) -- (-1.593,0.302) -- (-1.572,0) -- (-1.591,-0.286) -- (-1.712,-0.946) -- (-1.727,-1.086) -- (-1.729,-1.206) -- (-1.716,-1.31) -- (-1.69,-1.398) -- (-1.65,-1.475) -- (-1.598,-1.538) -- (-1.514,-1.598) -- (-1.414,-1.634) -- (-1.306,-1.643) -- (-1.19,-1.626) -- (-1.078,-1.583) -- (-0.97,-1.517) -- (-0.87,-1.429) -- (-0.778,-1.318) -- (-0.71,-1.209) -- (-0.65,-1.083) -- (-0.602,-0.948) -- (-0.564,-0.798) -- (-0.52,-0.462) -- (-0.506,-0.006) -- cycle;
  \end{scope}

  \foreach \n in {0,...,8}{
    \node[pole] at (-\n,0) {};
  }

  \node[root] at (-1.7263,1.2381) {};
  \node[root] at (-1.7263,-1.2381) {};
  \node[root] at (-3.7265,0.5407) {};
  \node[root] at (-3.7265,-0.5407) {};
  \node[root] at (-7.9994,0) {};
  \node[root] at (-7.0044,0) {};
  \node[root] at (-5.9716,0) {};
  \node[root] at (-5.1191,0) {};
  \node[lab, red, above left] at (-1.7263,1.2381) {$z_1$};
  \node[lab, red, below left] at (-1.7263,-1.2381) {$\overline{z_1}$};
  \node[lab, red, above left] at (-3.7265,0.5407) {$z_2$};
  \node[lab, red, below left] at (-3.7265,-0.5407) {$\overline{z_2}$};
  \node[lab, red] at (-7.95,0.32) {$\alpha_4$};
  \node[lab, red] at (-7.05,0.32) {$\beta_4$};
  \node[lab, red] at (-6.05,0.32) {$\alpha_3$};
  \node[lab, red] at (-5.1,0.32) {$\beta_3$};

  \begin{scope}[shift={(-8,1.85)}]
    \draw[reline] (0,0) -- (0.45,0) node[lab, right, black] {$\operatorname{Re}P=0$};
    \draw[imline] (0,-0.38) -- (0.45,-0.38) node[lab, right, black] {$\operatorname{Im}P=0$};
    \draw[modline, line width=0.5pt] (0,-0.76) -- (0.45,-0.76) node[lab, right, black] {$\left|P\right|=10^{k/2}$};
    \node[root] at (2.75,0) {};
    \node[lab, right] at (2.85,0) {zero};
    \node[pole] at (2.75,-0.38) {};
    \node[lab, right] at (2.85,-0.38) {pole};
  \end{scope}
\end{tikzpicture}
\caption{The complex $a$-plane for $P\left(a\right)=\gamma\left(a,1\right)$. Here, $k=-2,-1,0,1,2$. The zeros lie where the curves $\operatorname{Re}P=0$ and $\operatorname{Im}P=0$ intersect. The non-real zeros are $z_1\approx-1.726+1.238i$ and $z_2\approx-3.726+0.541i$, together with their conjugates. The real zeros $\alpha_4,\beta_4\in I_4$ and $\alpha_3,\beta_3\in I_3$ lie right next to the poles $-8,\dots,-5$ (see Figure~\ref{fig:gamma-zoom}).}
\label{fig:gamma-complex}
\end{figure}
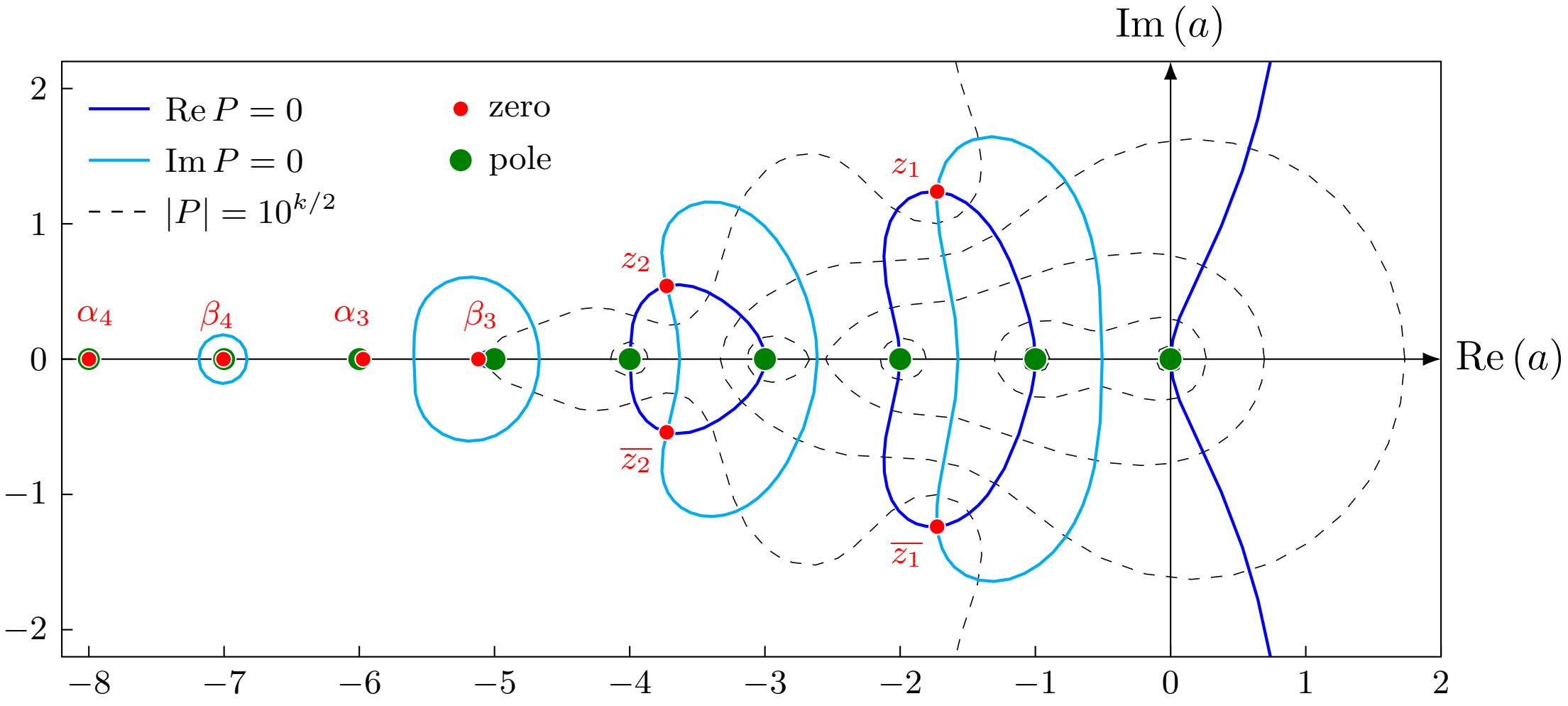

To study the zeros of $T_m\left(x\right)$, we center the variable at $m$ by using the substitution $x=m-w$. Since \[\left(m-w-1\right)_j=\frac{\Gamma\left(m-w\right)}{\Gamma\left(m-w-j\right)},\]
by re-indexing with $k=m-1-j$, we have \[
T_m\left(m-w\right)=\Gamma\left(m-w\right)\sum_{j=0}^{m-1}\frac{1}{\Gamma\left(m-w-j\right)}=\Gamma\left(m-w\right)\sum_{k=0}^{m-1}\frac{1}{\Gamma\left(k+1-w\right)}.
\]
Hence, we define the entire functions \[
F_m\left(w\right):=\frac{T_m\left(m-w\right)}{\Gamma\left(m-w\right)}=\sum_{k=0}^{m-1}\frac{1}{\Gamma\left(k+1-w\right)}\quad\text{and}\quad F\left(w\right):=\sum_{k=0}^{\infty}\frac{1}{\Gamma\left(k+1-w\right)}.\]
\begin{proposition}\label{prop:limit}
The sequence $F_m$ converges to $F$ locally uniformly on $\mathbb{C}$. 
\end{proposition}
\begin{proof}
It suffices to prove that for every compact $K\subset \mathbb{C}$, with $M:=\max_K\left|w\right|$ and $N:=\lfloor M\rfloor+2$, there exists a constant $C_K$ such that \begin{equation}\label{eq:tail}
\sup_{w\in K}\sum_{k\ge m}\left|\frac{1}{\Gamma\left(k+1-w\right)}\right|\le\frac{C_K}{\Gamma\left(m+1-M\right)}\quad\text{for all }m\ge N.
\end{equation}
In particular, \[\sup_{K}\left|F-F_m\right|\le \frac{C_K}{\Gamma\left(m+1-M\right)}.\]
For $w\in K$ and $k\ge N$, the functional equation of $\Gamma$ and $\left|j-w\right|\ge j-M$ gives
\[
\left|\frac{1}{\Gamma\left(k+1-w\right)}\right|
=\left|\frac{1}{\Gamma\left(N+1-w\right)}\right|\prod_{j=N+1}^{k}\frac{1}{\left|j-w\right|}
\le A_K\frac{\Gamma\left(N+1-M\right)}{\Gamma\left(k+1-M\right)},
\]
where $A_K:=\max_{w\in K}\left|1/\Gamma\left(N+1-w\right)\right|$. Since $k\ge m \ge N = \lfloor M \rfloor + 2 > M+1$, consecutive terms satisfy \(\frac{\Gamma(k+1 - M)}{\Gamma(k+2 - M)} = \frac{1}{k+1 - M} < \frac{1}{2}\), so  summing over $k\ge m$ gives \(\sum_{k \ge m} \frac{1}{\Gamma(k+1 - M)} \le \frac{2}{\Gamma(m+1 - M)}\). Thus, we obtain
\eqref{eq:tail} with $C_K=2A_K\Gamma\left(N+1-M\right)$.
\end{proof}
It is also interesting to note that
\[F\left(w\right)=E_{1,1-w}\left(1\right)=e\gamma^\ast\left(-w,1\right)=\frac{eP\left(-w\right)}{\Gamma\left(-w\right)},\]
where $E_{\alpha,\beta}\left(z\right)=\sum_{k\ge0}z^k/\Gamma\left(\alpha k+\beta\right)$ denotes the two-parameter Mittag-Leffler function \cite{GKMR} and $\gamma^\ast$ is Tricomi's entire incomplete gamma function \cite[\S8.2]{DLMF}. The first equality holds by the definition of $E_{\alpha,\beta}$ with $\alpha=1$, $\beta=1-w$ and $z=1$. Next, the expansion \cite[Eq. 8.7.1]{DLMF} gives
\[
\gamma^{\ast}\left(a,1\right)=e^{-1}\sum_{k=0}^{\infty}\frac{1}{\Gamma\left(a+k+1\right)}=\frac{P\left(a\right)}{\Gamma\left(a\right)},
\]
and setting $a=-w$ proves the remaining two.
\begin{lemma}\label{lem:Fzeros}
The zeros of $F$ are exactly the numbers $-z$ with $P\left(z\right)=0$, with the same multiplicities. Consequently $F$ has exactly four non-real zeros, namely the negatives of \eqref{eq:Pcomplex}. Its real zeros are $-\alpha_n$ and $-\beta_n$ for $n\ge3$. They are simple, and there are exactly two in each interval $\left(2n-1,2n\right)$ with $n\ge3$ and none elsewhere.
\end{lemma}
See Figure \ref{fig:gamma-complex} for a visualization.
\begin{proof}
If $w=k\in\left\{0,1,2,\ldots\right\}$, then $F\left(k\right)=\sum_{j\ge k}1/\left(j-k\right)!=e\ne0$, while $P$ has a pole at $-k$. Otherwise $1/\Gamma\left(-w\right)$ is finite and non-zero and $P$ is holomorphic at $-w$, so $F\left(w\right)=eP\left(-w\right)/\Gamma\left(-w\right)$ vanishes exactly when $P\left(-w\right)$ does, to the same order. The rest follows from Gronwall's theorem, Theorem \ref{thm:pzerodistribution} and Corollary \ref{cor:simple}, since $z\in I_n$ if and only if $-z\in\left(2n-1,2n\right)$.
\end{proof}

We can now transfer these facts to $T_m$.
\begin{theorem}\label{thm:Tm-asymptotic}
The following hold.
\begin{enumerate}
\itemsep 0em
\item There exists $m_0$ such that, for every $m\ge m_0$, the polynomial $T_m$ has at least four non-real zeros, counted with multiplicity.
\item Let $w_0$ be a real zero of $F$ and let $\varepsilon>0$ be smaller than the distance from $w_0$ to the other zeros of $F$ and to $\mathbb{Z}$. For all sufficiently large $m$, $T_m$ has exactly one zero in the disc $\left|x-\left(m-w_0\right)\right|<\varepsilon$, and this zero is real and simple.
\item Let $w_0$ be a simple zero of $F$ and let $\delta>0$. The zero $x_m$ of $T_m$ associated with $w_0$ by (a) or (b) satisfies
\[
x_m=m-w_0+O\left(\frac{1}{\Gamma\left(m+1-\left|w_0\right|-\delta\right)}\right)\quad\text{for }m\text{ sufficiently large}.
\]
\end{enumerate}
\end{theorem}

\begin{proof}
Multiplying by the zero-free function $\Gamma\left(m-w\right)$ does not change zeros or their multiplicities where it is holomorphic, so the zeros of $F_m$ in a region avoiding $\left\{m,m+1,m+2,\ldots\right\}$ correspond, with multiplicity, to the zeros of $T_m$ under $x=m-w$.

We first prove (a). By Lemma \ref{lem:Fzeros}, the zeros of $F$ in the upper half-plane have total multiplicity two. Surround each of them by a closed disc in the upper half-plane, with the discs disjoint and free of any zeros of $F$ on their boundaries (and containing no other zeros of \(F\) in their closures). By Proposition \ref{prop:limit} and Theorem \ref{thm:hurwitz}, for large $m$, the function $F_m$ has zeros of total multiplicity two in these discs. The discs contain no real points, so the corresponding zeros $x=m-w$ of $T_m$ lie in the lower half-plane, and since $T_m$ has real coefficients their conjugates are also zeros.

For (b), let $D$ be the disc $\left|w-w_0\right|<\varepsilon$. By Lemma \ref{lem:Fzeros} and Theorem \ref{thm:hurwitz}, for large $m$ the function $F_m$ has exactly one zero $w_m$ in $D$, and it is simple. Since $F_m$ is real on the real axis, $\overline{w_m}$ is also a zero in $D$, so $w_m$ is real. As $D$ contains no integers, $x_m=m-w_m$ is a simple real zero of $T_m$.

Lastly, for (c), since \(w_0\) is a simple zero of \(F\), we may choose a closed disc \(K\) about \(w_0\), of radius \(\rho\le\delta\), and a constant \(c>0\) such that \(\lvert F(w) \rvert \ge c \lvert w - w_0 \rvert\) on \(K\). By Hurwitz's theorem, applied to discs about \(w_0\) of radius less than \(\rho\), we have \(w_m \in K\) for all sufficiently large \(m\), and \(F_m(w_m) = 0\). Hence
\[c\lvert w_m - w_0 \rvert \le \lvert F(w_m) \rvert = \lvert F(w_m) - F_m(w_m) \rvert \le \sup_K \lvert F - F_m \rvert\le\frac{C_K}{\Gamma\left(m+1-\left|w_0\right|-\rho\right)}\]
by Proposition \ref{prop:limit}, since \(\max_K\lvert w\rvert\le\lvert w_0\rvert+\rho\) and \(\Gamma\) is increasing on \(\left[2,\infty\right)\). As \(\rho\le\delta\) and \(x_m-\left(m-w_0\right)=w_0-w_m\), the claimed estimate follows.
\end{proof}

In fact, it is not too hard to strengthen the result in Theorem~\ref{thm:Tm-asymptotic} (c) to obtain the exact asymptotic formula for the zeros of \(T_m\), so that the arbitrary \(\delta > 0\) is not lost. The claim is that as \(m \to \infty\), 
\[x_m = m - w_0 - \frac{1}{F'(w_0) \Gamma(m + 1 -w_0)} \left(1 + O\left(\frac{1}{m}\right)\right).\]
Here is the proof. Since \(F\) is entire with \(F(w_0) = 0, F'(w_0) \ne 0\), by Taylor's theorem, \(F(w_m) = F'(w_0) (w_m - w_0) (1 + O(\lvert w_m - w_0 \rvert))\). On the other hand, since \(F_m(w_m) = 0\), we have
\[F(w_m) = F(w_m) - F_m(w_m) = \sum_{k \ge m} \frac{1}{\Gamma(k+1 - w_m)} = \frac{1}{\Gamma(m+1 - w_m)} \sum_{j \ge 0} \frac{1}{\prod_{r=0}^{j-1} (m + 1 + r - w_m)}.\]
Take \(m\) sufficiently large, so that \(\lvert m+ 1 -w_m \rvert \ge \frac{m}{2} \ge 2\). Then, the \(j\)-th term (\(j \ge 1\)) has modulus at most \(\lvert m+1 -w_m \rvert^{-1} 2^{-(j-1)}\), so the series equals \(1 + O(m^{-1})\). 

By Theorem~\ref{thm:Tm-asymptotic} (c) with \(\delta = 1\), \(\lvert w_m - w_0 \rvert = O(1/\Gamma(m - \lvert w_0 \rvert)) = o(m^{-2})\). Writing \(z = m+1 -w_0\) and \(\eta = w_0 - w_m\), we have, for all sufficiently large \(m\), that \(\mathrm{Re}(z + t \eta) \to \infty\) uniformly for \(t \in [0,1]\). Thus, by the asymptotic expansion of the digamma function \(\psi(u) = \Gamma'(u)/ \Gamma(u) = \log u + O(\lvert u \rvert^{-1})\) (see \cite[\S5.11]{DLMF}), we obtain 
\[\log \frac{\Gamma(m+1 - w_m)}{\Gamma(m + 1 -w_0)}= \int_0^1 \eta \psi ( z + t \eta) \ \mathrm{d}t = O(\lvert w_m - w_0 \rvert \log m) = o\left(\frac{1}{m}\right).\]
Thus, \(\frac{\Gamma(m+1 - w_0)}{\Gamma(m + 1 -w_m)} =1 + o(m^{-1})\). Combining the above estimates, we get 
\[F'(w_0) (w_m - w_0)(1 + o(m^{-1})) = \frac{1}{\Gamma(m + 1 -w_0)} \left(1 + O \left(\frac{1}{m} \right)\right).\]
Finally, dividing by \(F'(w_0)\) and writing \(x_m - (m - w_0) = -(w_m - w_0)\) yields the claim.

\begin{remark}\label{rem:rate}
By Lemma \ref{lem:Fzeros}, the only non-real zeros of $F$ are the negatives of \eqref{eq:Pcomplex}, and its first real zeros are approximately $5.119$, $5.972$, $7.004$ and $7.999$ (see Figures \ref{fig:gamma-overview}, \ref{fig:gamma-zoom} and \ref{fig:gamma-complex}).
\end{remark}
\section{Towards the exact zero count of $T_m$}
\subsection{Locating the real zeros of $T_m$}\label{sec:real}

The starting point is a monotonicity in $m$.

\begin{lemma}\label{lem:monotone}
For every real $w<m+1$, we have $F_m\left(w\right)<F\left(w\right)$.
\end{lemma}

\begin{proof}
We have $F\left(w\right)-F_m\left(w\right)=\sum_{k\ge m}1/\Gamma\left(k+1-w\right)$, and every term is positive because $k+1-w\ge m+1-w>0$ and $\Gamma>0$ on $\left(0,\infty\right)$.
\end{proof}

So any point at which the \emph{limit} function $F$ is negative is a point at which \emph{every} $F_m$ is negative, provided only that the point lies to the left of $m+1$. Bourguet's estimate supplies such points: by \eqref{eq:midpoint}, $P\left(c_n\right)<0$ for $n\ge3$, while $\Gamma\left(c_n\right)>0$ by \eqref{eqn: modified functional equation for gamma}, so
\begin{equation}\label{eq:Fneg}
F\left(2n-\tfrac12\right)=\frac{eP\left(\tfrac12-2n\right)}{\Gamma\left(\tfrac12-2n\right)}<0\quad\text{for all }n\ge 3.
\end{equation}

\begin{theorem}\label{thm:real-count}
Let $m\ge5$. Then
\begin{enumerate}
\itemsep 0em
\item $T_m(1) =1, \ T_m\left(r\right)=\left\lfloor e\left(r-1\right)!\right\rfloor>0$ for every integer $r$ with $2\le r\le m$;
\item $T_m\left(m-2n+\tfrac12\right)<0$ for every integer $n$ with $3\le n\le \frac{m-1}{2}$;
\item $\operatorname{sign}T_m\left(x\right)=\left(-1\right)^{m-1}$ for every real $x\le0$. In particular, $T_m$ has no zero in $\left(-\infty,0\right]$.
\end{enumerate}
Consequently $T_m$ has at least two zeros in each interval $\left(m-2n,m-2n+1\right)$ with $3\le n\le \frac{m-1}{2}$, and at least one zero in $\left(0,1\right)$ when $m$ is even. These zeros are distinct, and there are at least
\[
2\left(\left\lfloor\tfrac{m-1}{2}\right\rfloor-2\right)+\begin{cases}1,&m\text{ even}\\0,&m\text{ odd}\end{cases}=m-5
\]
of them.
\end{theorem}

\begin{proof}
(a) is \eqref{eq:intvalues}, together with $T_m\left(1\right)=1$.

For (b), put $w=2n-\tfrac12$, so that $x=m-w=m-2n+\tfrac12$. The hypothesis $2n\le m-1$ gives $x\ge\tfrac32>0$, hence $\Gamma\left(x\right)>0$, and $w\le m-\tfrac32<m+1$. By Lemma \ref{lem:monotone} and \eqref{eq:Fneg},
\[
T_m\left(m-2n+\tfrac12\right)=\Gamma\left(x\right)F_m\left(w\right)<\Gamma\left(x\right)F\left(w\right)<0.
\]
Lastly, for (c), write \[T_m\left(x\right)=\sum_{j=0}^{m-1}\left(-1\right)^j a_j\quad\text{where }a_j:=\left|\ff{x-1}{j}\right|=\prod_{i=1}^{j}\left(i-x\right).\]
This is valid because each factor $x-i$ is negative for $x\le0$. The sequence $\left(a_j\right)$ is non-decreasing, since $a_{j+1}/a_j=j+1-x\ge1$, and $a_{m-1}>a_{m-2}$ because $m-1-x\ge m-1\ge4>1$. Hence
\[
\left(-1\right)^{m-1}T_m\left(x\right)=a_{m-1}-a_{m-2}+a_{m-3}-\cdots\pm a_0>0,
\]
on grouping the terms in consecutive pairs from the top: each pair is non-negative, the first is strictly positive, and a leftover term $a_0=1$ is positive.

For the final statement, fix $n$ with $3\le n\le \frac{m-1}{2}$. The endpoints $m-2n$ and $m-2n+1$ are integers in $\left[1,m-1\right]$, so $T_m$ is positive at both by (a), while it is negative at the midpoint by (b). By the intermediate value theorem, there exists a zero in each half of $\left(m-2n,m-2n+1\right)$. These intervals are pairwise disjoint and contained in $\left[1,m\right]$. If $m$ is even, then $T_m\left(0\right)<0$ by (c) and $T_m\left(1\right)=1>0$, giving a further zero in $\left(0,1\right)$. Counting, with $K:=\left\lfloor \frac{m-1}{2}\right\rfloor$, the admissible $n$ are $3,\ldots,K$, so the number of zeros obtained is $2\left(K-2\right)$ for odd $m=2K+1$ and $2\left(K-2\right)+1$ for even $m=2K+2$. Note that both equal $m-5$.
\end{proof}

\begin{remark}
Part (b) of Theorem \ref{thm:real-count} is the only place in the proof of Theorem \ref{thm:main} where a transcendental estimate is used, and that estimate is exactly Bourguet's inequality \eqref{eq:midpoint}. The count of the non-real zeros in Section \ref{sec:four} is purely algebraic and, in particular, does not rely on Gronwall's theorem. It is interesting that an estimate of the incomplete gamma function at half-integers pins down the sign of an integer polynomial of degree $m-1$ at a half-integer point.
\end{remark}

\subsection{Four non-real zeros for every \texorpdfstring{$m\ge7$}{m>=7}}\label{sec:four}

Theorem \ref{thm:Tm-asymptotic}(a) gives four non-real zeros only for $m$ beyond an ineffective threshold because Theorem \ref{thm:hurwitz} was applied to the limit function $F$. To make the argument effective, we compare every $T_m$ with $m\ge7$ with the single polynomial $T_8$. By the splitting identity \eqref{eq:Tsplit}, after the shift $x=y+m-8$, $T_m$ becomes $T_8$ plus a rational function that is bounded by $1$ there, uniformly in $m$. Rouch\'e's theorem then reduces everything to a finite computation with the integer polynomial $T_8$, which can be done in exact rational arithmetic (Lemma \ref{lem:certified}).

Let \[\zeta_1:=1.7263+1.2381i\quad\text{and}\quad \zeta_2:=3.7265+0.5407i.\]
These Gaussian rationals approximate, to within $10^{-4}$, the two zeros $1.72629761\ldots+1.23809204\ldots i$ and $3.72647305\ldots+0.54067466\ldots i$ of $F$ in the upper half-plane, so their negatives approximate the corresponding zeros of \(P\) in the lower half-plane in \eqref{eq:Pcomplex}. Only the exact values $\zeta_1,\zeta_2$ enter the argument below. Next, let $r:=\tfrac{1}{10}$, let $ D_j:=\left\{w\in\mathbb{C}:\left|w-\zeta_j\right|<r\right\}$ denote the disc of radius $r$ centered at $\zeta_j$, and put $y_j:=8-\zeta_j$, so that $w\in D_j$ if and only if $8-w\in B\left(y_j;r\right)$.

\begin{figure}[htbp]
\centering
\begin{tikzpicture}[>=Latex, x=1.26cm, y=1.26cm,
    reline/.style={blue, line width=0.8pt, line join=round},
    imline/.style={cyan, line width=0.8pt, line join=round},
    modline/.style={black, dashed, line width=0.3pt, line join=round},
    root/.style={circle, fill=red, draw=white, line width=0.4pt, inner sep=1.5pt},
    pole/.style={circle, fill=green!50!black, draw=white, line width=0.4pt, inner sep=2.2pt},
    disk/.style={draw=red, fill=red!15, line width=0.6pt},
    lab/.style={font=\footnotesize}]

  \draw[black, line width=0.4pt] (-8.2,-2.2) rectangle (2,2.2);
  \draw[->] (-8.2,0) -- (2,0) node[right] {$\operatorname{Re}\left(a\right)$};
  \draw[->] (0,-2.2) -- (0,2.2) node[above] {$\operatorname{Im}\left(a\right)$};
  \foreach \k in {-8,...,2}{
    \draw[black] (\k,-2.2) -- (\k,-2.12);
    \node[lab, below] at (\k,-2.2) {$\k$};
  }
  \foreach \k in {-2,...,2}{
    \draw[black] (-8.2,\k) -- (-8.12,\k);
    \node[lab, left] at (-8.2,\k) {$\k$};
  }

  \begin{scope}
    \clip (-8.2,-2.2) rectangle (2,2.2);
    \fill[red!15] (-1.7263,-1.2381) circle [radius=0.1];
    \fill[red!15] (-3.7265,-0.5407) circle [radius=0.1];
  \draw[modline] (-5.991,0) -- (-6.01,0.018) -- (-6.027,0) -- (-6.011,-0.018) -- (-5.992,-0.006) -- cycle;
  \draw[modline] (-1.589,2.198) -- (-1.552,2.042) -- (-1.428,1.662) -- (-1.397,1.446) -- (-1.408,1.322) -- (-1.442,1.214) -- (-1.501,1.122) -- (-1.578,1.054) -- (-1.73,1.002) -- (-1.898,1.026) -- (-2.064,1.122) -- (-2.338,1.383) -- (-2.462,1.472) -- (-2.626,1.522) -- (-2.798,1.503) -- (-2.894,1.463) -- (-2.986,1.402) -- (-3.138,1.23) -- (-3.232,1.03) -- (-3.385,0.522) -- (-3.466,0.386) -- (-3.562,0.294) -- (-3.646,0.256) -- (-3.734,0.25) -- (-4.138,0.369) -- (-4.258,0.381) -- (-4.37,0.37) -- (-4.942,0.16) -- (-5.022,0.088) -- (-5.048,0) -- (-5.022,-0.088) -- (-4.942,-0.16) -- (-4.37,-0.37) -- (-4.258,-0.381) -- (-4.138,-0.369) -- (-3.734,-0.25) -- (-3.646,-0.256) -- (-3.562,-0.294) -- (-3.466,-0.386) -- (-3.385,-0.522) -- (-3.232,-1.03) -- (-3.138,-1.23) -- (-2.986,-1.402) -- (-2.894,-1.463) -- (-2.798,-1.503) -- (-2.626,-1.522) -- (-2.462,-1.472) -- (-2.338,-1.383) -- (-2.064,-1.122) -- (-1.898,-1.026) -- (-1.73,-1.002) -- (-1.578,-1.054) -- (-1.501,-1.122) -- (-1.442,-1.214) -- (-1.408,-1.322) -- (-1.397,-1.446) -- (-1.428,-1.662) -- (-1.552,-2.042) -- (-1.589,-2.198);
  \draw[modline] (-4.966,0) -- (-4.994,0.028) -- (-5.021,0) -- (-4.998,-0.027) -- (-4.966,-0.005) -- cycle;
  \draw[modline] (-3.865,0) -- (-3.875,0.046) -- (-3.906,0.089) -- (-4.002,0.127) -- (-4.097,0.094) -- (-4.128,0.054) -- (-4.14,0.006) -- (-4.133,-0.042) -- (-4.105,-0.086) -- (-4.014,-0.127) -- (-3.912,-0.094) -- (-3.879,-0.054) -- (-3.865,-0.006) -- cycle;
  \draw[modline] (1.732,0) -- (1.702,0.318) -- (1.611,0.622) -- (1.466,0.902) -- (1.27,1.148) -- (1.03,1.351) -- (0.758,1.502) -- (0.462,1.596) -- (0.154,1.628) -- (-0.186,1.588) -- (-0.514,1.47) -- (-0.778,1.311) -- (-1.278,0.93) -- (-1.538,0.797) -- (-1.786,0.743) -- (-2.398,0.708) -- (-2.59,0.662) -- (-2.778,0.588) -- (-3.002,0.461) -- (-3.178,0.312) -- (-3.292,0.15) -- (-3.33,0) -- (-3.292,-0.15) -- (-3.178,-0.312) -- (-3.002,-0.461) -- (-2.778,-0.588) -- (-2.59,-0.662) -- (-2.398,-0.708) -- (-1.786,-0.743) -- (-1.538,-0.797) -- (-1.278,-0.93) -- (-0.778,-1.311) -- (-0.514,-1.47) -- (-0.186,-1.588) -- (0.154,-1.628) -- (0.458,-1.597) -- (0.754,-1.504) -- (1.026,-1.354) -- (1.268,-1.15) -- (1.463,-0.906) -- (1.61,-0.626) -- (1.701,-0.322) -- (1.732,-0.006) -- cycle;
  \draw[modline] (-3.959,0) -- (-3.97,0.029) -- (-3.998,0.041) -- (-4.029,0.03) -- (-4.042,0.003) -- (-4.033,-0.026) -- (-4.006,-0.041) -- (-3.974,-0.032) -- (-3.959,-0.006) -- cycle;
  \draw[modline] (-2.672,0) -- (-2.696,0.054) -- (-2.77,0.118) -- (-2.85,0.157) -- (-2.934,0.171) -- (-3.01,0.16) -- (-3.074,0.125) -- (-3.117,0.07) -- (-3.133,0.006) -- (-3.121,-0.062) -- (-3.082,-0.117) -- (-3.022,-0.156) -- (-2.946,-0.171) -- (-2.862,-0.16) -- (-2.782,-0.125) -- (-2.703,-0.062) -- (-2.672,-0.006) -- cycle;
  \draw[modline] (0.693,0) -- (0.676,0.158) -- (0.625,0.31) -- (0.541,0.45) -- (0.43,0.569) -- (0.294,0.664) -- (0.142,0.732) -- (-0.026,0.773) -- (-0.21,0.786) -- (-0.47,0.765) -- (-0.786,0.7) -- (-1.57,0.438) -- (-1.982,0.397) -- (-2.134,0.363) -- (-2.262,0.305) -- (-2.383,0.218) -- (-2.509,0.086) -- (-2.551,0) -- (-2.509,-0.086) -- (-2.383,-0.218) -- (-2.262,-0.305) -- (-2.134,-0.363) -- (-1.982,-0.397) -- (-1.57,-0.438) -- (-0.79,-0.699) -- (-0.474,-0.765) -- (-0.214,-0.786) -- (-0.03,-0.773) -- (0.138,-0.733) -- (0.291,-0.666) -- (0.426,-0.572) -- (0.538,-0.454) -- (0.621,-0.318) -- (0.674,-0.166) -- (0.693,-0.006) -- cycle;
  \draw[modline] (-3.987,0) -- (-3.998,0.013) -- (-4.012,0.006) -- (-4.006,-0.012) -- (-3.988,-0.006) -- cycle;
  \draw[modline] (-2.941,0) -- (-2.954,0.034) -- (-2.99,0.053) -- (-3.03,0.04) -- (-3.048,0.006) -- (-3.038,-0.031) -- (-3.002,-0.052) -- (-2.962,-0.042) -- (-2.942,-0.006) -- cycle;
  \draw[modline] (-1.808,0) -- (-1.822,0.058) -- (-1.858,0.106) -- (-1.914,0.14) -- (-1.978,0.153) -- (-2.042,0.143) -- (-2.094,0.113) -- (-2.131,0.066) -- (-2.147,0.006) -- (-2.137,-0.054) -- (-2.102,-0.106) -- (-2.05,-0.14) -- (-1.99,-0.153) -- (-1.926,-0.145) -- (-1.866,-0.113) -- (-1.824,-0.062) -- (-1.808,-0.006) -- cycle;
  \draw[modline] (0.265,0) -- (0.24,0.118) -- (0.166,0.22) -- (0.054,0.286) -- (-0.078,0.308) -- (-0.202,0.292) -- (-0.506,0.203) -- (-0.59,0.212) -- (-0.858,0.285) -- (-1.042,0.277) -- (-1.146,0.235) -- (-1.228,0.17) -- (-1.285,0.086) -- (-1.303,0) -- (-1.285,-0.086) -- (-1.228,-0.17) -- (-1.146,-0.235) -- (-1.042,-0.277) -- (-0.858,-0.285) -- (-0.59,-0.212) -- (-0.506,-0.203) -- (-0.202,-0.292) -- (-0.078,-0.308) -- (0.054,-0.286) -- (0.162,-0.224) -- (0.236,-0.126) -- (0.265,-0.006) -- cycle;
  \draw[modline] (-2.983,0) -- (-2.998,0.017) -- (-3.016,0) -- (-3.002,-0.017) -- (-2.984,-0.006) -- cycle;
  \draw[modline] (-1.948,0) -- (-1.961,0.034) -- (-1.994,0.05) -- (-2.03,0.039) -- (-2.048,0.006) -- (-2.038,-0.03) -- (-2.006,-0.049) -- (-1.966,-0.038) -- (-1.948,-0.006) -- cycle;
  \draw[modline] (-0.892,0) -- (-0.922,0.07) -- (-0.99,0.099) -- (-1.062,0.074) -- (-1.096,0.006) -- (-1.07,-0.066) -- (-1.002,-0.099) -- (-0.927,-0.074) -- (-0.892,-0.006) -- cycle;
  \draw[modline] (0.093,0) -- (0.064,0.07) -- (-0.006,0.1) -- (-0.081,0.07) -- (-0.11,0) -- (-0.081,-0.07) -- (-0.01,-0.1) -- (0.06,-0.074) -- (0.093,-0.006) -- cycle;
  \draw[reline] (-5.972,0) -- (-5.982,0.014) -- (-5.999,0.006) -- (-5.994,-0.012) -- (-5.973,-0.006) -- cycle;
  \draw[reline] (-5,0) -- (-5.018,0.042) -- (-5.058,0.058) -- (-5.101,0.042) -- (-5.119,0) -- (-5.102,-0.041) -- (-5.062,-0.058) -- (-5.022,-0.045) -- (-5,-0.006) -- cycle;
  \draw[reline] (-3,0) -- (-3.014,0.089) -- (-3.054,0.176) -- (-3.122,0.267) -- (-3.21,0.353) -- (-3.318,0.435) -- (-3.43,0.499) -- (-3.534,0.536) -- (-3.634,0.55) -- (-3.718,0.543) -- (-3.794,0.516) -- (-3.858,0.473) -- (-3.914,0.411) -- (-3.953,0.338) -- (-3.979,0.254) -- (-4,0.026) -- (-3.985,-0.226) -- (-3.962,-0.315) -- (-3.926,-0.392) -- (-3.874,-0.458) -- (-3.81,-0.507) -- (-3.734,-0.539) -- (-3.654,-0.55) -- (-3.554,-0.541) -- (-3.45,-0.508) -- (-3.338,-0.448) -- (-3.226,-0.367) -- (-3.13,-0.276) -- (-3.058,-0.182) -- (-3.014,-0.089) -- (-3,-0.006) -- cycle;
  \draw[reline] (-1,0) -- (-1.011,0.142) -- (-1.046,0.307) -- (-1.114,0.531) -- (-1.19,0.726) -- (-1.262,0.868) -- (-1.338,0.984) -- (-1.422,1.081) -- (-1.514,1.157) -- (-1.622,1.214) -- (-1.734,1.239) -- (-1.842,1.229) -- (-1.938,1.186) -- (-2.016,1.114) -- (-2.073,1.018) -- (-2.108,0.898) -- (-2.12,0.758) -- (-2.103,0.554) -- (-2.015,0.154) -- (-2,0) -- (-2.015,-0.15) -- (-2.107,-0.582) -- (-2.119,-0.714) -- (-2.117,-0.834) -- (-2.097,-0.946) -- (-2.062,-1.042) -- (-2.01,-1.122) -- (-1.942,-1.184) -- (-1.878,-1.218) -- (-1.806,-1.236) -- (-1.73,-1.238) -- (-1.65,-1.223) -- (-1.57,-1.191) -- (-1.494,-1.143) -- (-1.422,-1.081) -- (-1.354,-1.005) -- (-1.23,-0.81) -- (-1.122,-0.554) -- (-1.03,-0.242) -- (-1.008,-0.118) -- (-1,-0.006) -- cycle;
  \draw[reline] (0.738,2.198) -- (0.646,1.778) -- (0.531,1.39) -- (0.375,0.982) -- (0.066,0.306) -- (0.016,0.142) -- (0,0) -- (0.016,-0.142) -- (0.066,-0.306) -- (0.375,-0.982) -- (0.531,-1.39) -- (0.646,-1.778) -- (0.738,-2.198);
  \draw[imline] (-6.83,0) -- (-6.844,0.07) -- (-6.88,0.126) -- (-6.938,0.166) -- (-7.006,0.18) -- (-7.077,0.166) -- (-7.135,0.126) -- (-7.173,0.07) -- (-7.187,0) -- (-7.173,-0.07) -- (-7.135,-0.126) -- (-7.078,-0.165) -- (-7.01,-0.18) -- (-6.942,-0.167) -- (-6.884,-0.13) -- (-6.845,-0.074) -- (-6.83,-0.006) -- cycle;
  \draw[imline] (-4.669,0) -- (-4.678,0.114) -- (-4.706,0.226) -- (-4.752,0.33) -- (-4.814,0.423) -- (-4.89,0.5) -- (-4.974,0.556) -- (-5.066,0.592) -- (-5.166,0.606) -- (-5.266,0.598) -- (-5.358,0.567) -- (-5.442,0.515) -- (-5.508,0.446) -- (-5.552,0.37) -- (-5.579,0.282) -- (-5.593,0.178) -- (-5.597,0.026) -- (-5.585,-0.254) -- (-5.561,-0.346) -- (-5.522,-0.426) -- (-5.462,-0.498) -- (-5.382,-0.555) -- (-5.29,-0.592) -- (-5.194,-0.606) -- (-5.09,-0.597) -- (-4.994,-0.566) -- (-4.906,-0.513) -- (-4.826,-0.438) -- (-4.761,-0.346) -- (-4.71,-0.238) -- (-4.679,-0.122) -- (-4.669,-0.006) -- cycle;
  \draw[imline] (-2.613,0) -- (-2.622,0.15) -- (-2.65,0.302) -- (-2.697,0.462) -- (-2.76,0.618) -- (-2.834,0.761) -- (-2.918,0.886) -- (-3.006,0.986) -- (-3.102,1.065) -- (-3.214,1.126) -- (-3.33,1.158) -- (-3.446,1.161) -- (-3.552,1.134) -- (-3.642,1.079) -- (-3.709,1.002) -- (-3.749,0.906) -- (-3.763,0.79) -- (-3.745,0.622) -- (-3.649,0.21) -- (-3.63,0) -- (-3.652,-0.23) -- (-3.753,-0.67) -- (-3.762,-0.83) -- (-3.747,-0.914) -- (-3.718,-0.986) -- (-3.674,-1.048) -- (-3.618,-1.098) -- (-3.55,-1.135) -- (-3.47,-1.158) -- (-3.386,-1.163) -- (-3.298,-1.152) -- (-3.214,-1.126) -- (-3.13,-1.083) -- (-3.05,-1.026) -- (-2.974,-0.953) -- (-2.902,-0.865) -- (-2.834,-0.761) -- (-2.714,-0.509) -- (-2.638,-0.25) -- (-2.613,-0.006) -- cycle;
  \draw[imline] (-0.506,0) -- (-0.525,0.522) -- (-0.55,0.721) -- (-0.588,0.898) -- (-0.642,1.064) -- (-0.71,1.209) -- (-0.794,1.34) -- (-0.894,1.453) -- (-1.03,1.557) -- (-1.174,1.621) -- (-1.322,1.644) -- (-1.462,1.621) -- (-1.522,1.594) -- (-1.578,1.556) -- (-1.662,1.456) -- (-1.712,1.326) -- (-1.73,1.162) -- (-1.708,0.922) -- (-1.593,0.302) -- (-1.572,0) -- (-1.591,-0.286) -- (-1.712,-0.946) -- (-1.727,-1.086) -- (-1.729,-1.206) -- (-1.716,-1.31) -- (-1.69,-1.398) -- (-1.65,-1.475) -- (-1.598,-1.538) -- (-1.514,-1.598) -- (-1.414,-1.634) -- (-1.306,-1.643) -- (-1.19,-1.626) -- (-1.078,-1.583) -- (-0.97,-1.517) -- (-0.87,-1.429) -- (-0.778,-1.318) -- (-0.71,-1.209) -- (-0.65,-1.083) -- (-0.602,-0.948) -- (-0.564,-0.798) -- (-0.52,-0.462) -- (-0.506,-0.006) -- cycle;
    \draw[red, line width=0.6pt] (-1.7263,-1.2381) circle [radius=0.1];
    \draw[red, line width=0.6pt] (-3.7265,-0.5407) circle [radius=0.1];
  \end{scope}

  \foreach \n in {0,...,8}{
    \node[pole] at (-\n,0) {};
  }

  \node[root] at (-1.7263,1.2381) {};
  \node[root] at (-1.7263,-1.2381) {};
  \node[root] at (-3.7265,0.5407) {};
  \node[root] at (-3.7265,-0.5407) {};
  \node[root] at (-7.9994,0) {};
  \node[root] at (-7.0044,0) {};
  \node[root] at (-5.9716,0) {};
  \node[root] at (-5.1191,0) {};
  \node[lab, red, above left] at (-1.7263,1.2381) {$z_1$};
  \draw[red, line width=0.4pt] (-1.797,-1.309) -- (-2.25,-1.8);
  \node[lab, red, left] at (-2.25,-1.8) {$\overline{z_1}\approx-\zeta_1$};
  \node[lab, red, above left] at (-3.7265,0.5407) {$z_2$};
  \node[lab, red, below left] at (-3.7265,-0.5407) {$\overline{z_2} \approx -\zeta_2$};
 \node[lab, red] at (-7.95,0.32) {$\alpha_4$};
  \node[lab, red] at (-7.05,0.32) {$\beta_4$};
  \node[lab, red] at (-6.05,0.32) {$\alpha_3$};
  \node[lab, red] at (-5.1,0.32) {$\beta_3$};

  \begin{scope}[shift={(-8,1.85)}]
    \draw[reline] (0,0) -- (0.45,0) node[lab, right, black] {$\operatorname{Re}P=0$};
    \draw[imline] (0,-0.38) -- (0.45,-0.38) node[lab, right, black] {$\operatorname{Im}P=0$};
    \draw[modline, line width=0.5pt] (0,-0.76) -- (0.45,-0.76) node[lab, right, black] {$\left|P\right|=10^{k/2}$};
    \node[root] at (2.75,0) {};
    \node[lab, right] at (2.85,0) {zero};
    \node[pole] at (2.75,-0.38) {};
    \node[lab, right] at (2.85,-0.38) {pole};
    \draw[disk] (2.75,-0.76) circle [radius=0.1];
    \node[lab, right] at (2.85,-0.76) {$-D_j$};
  \end{scope}
\end{tikzpicture}
\caption{The complex $a$-plane for $P\left(a\right)=\gamma\left(a,1\right)$, where $k=-2,-1,0,1,2$. This includes a superimposition of Figure \ref{fig:gamma-complex} on the shaded discs of radius $r=\tfrac{1}{10}$ about $\overline{z_1} \approx -\zeta_1$ and $\overline{z_2}\approx -\zeta_2$, which are the reflections $-D_j=\left\{-w:w\in D_j\right\}$ of the discs $D_j$.}
\label{fig:gamma-complex with discs}
\end{figure}
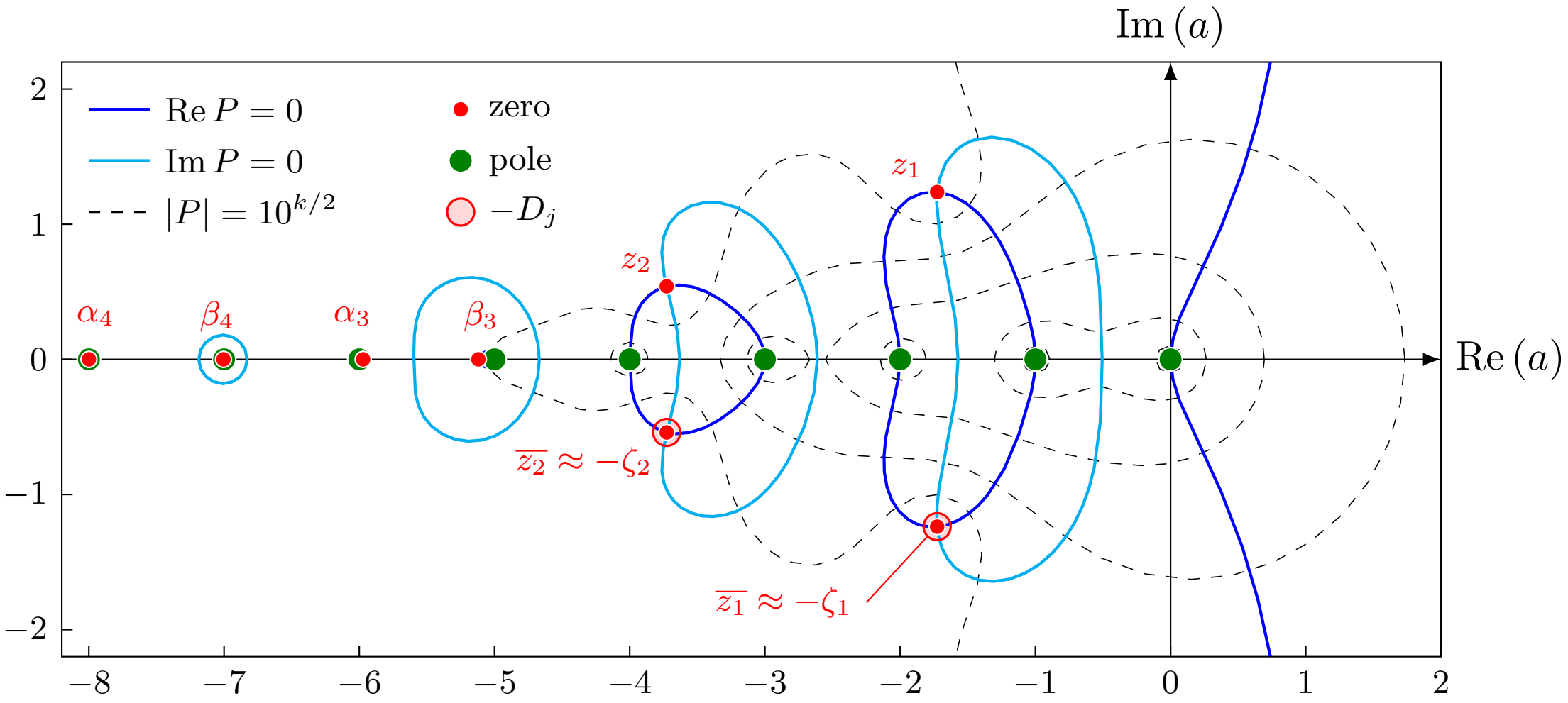
\begin{lemma}\label{lem:certified} We have
\[
T_8\left(x\right)=x^7-27x^6+302x^5-1799x^4+6110x^3-11703x^2+11537x-4420,
\]
and, for $j=1,2$, write $T_8\left(y_j+h\right)=\sum_{k=0}^{7}c_{j,k}h^k$. Then, the following hold.
\begin{enumerate}
\itemsep 0em
\item $\left|c_{1,0}\right|<\tfrac{1}{5}$, $\left|c_{1,1}\right|>1200$ and $\left|c_{1,k}\right|<2100$ for $2\le k\le7$.
\item $\left|c_{2,0}\right|<\tfrac{3}{10}$, $\left|c_{2,1}\right|>70$ and $\left|c_{2,k}\right|<110$ for $2\le k\le7$.
\item For $j=1,2$ and every $h\in\mathbb{C}$ with $\left|h\right|=r$,
\begin{equation}\label{eq:pellet}
\left|T_8\left(y_j+h\right)-c_{j,1}h\right|+1<\left|c_{j,1}h\right|.
\end{equation}
\end{enumerate}
\end{lemma}

\begin{proof}
Since $T_8$ has integer coefficients and $y_j\in10^{-4}\mathbb{Z}\left[i\right]$, each coefficient $c_{j,k}=T_8^{\left(k\right)}\left(y_j\right)/k!$ is a Gaussian rational. Each of the bounds in (a) and (b) amounts to comparing the rational number $\left|c_{j,k}\right|^2$ with the square of a rational number. We computed the $c_{j,k}$ and carried out these comparisons in exact rational arithmetic. The resulting values, rounded, are listed in Table \ref{tab:taylor}, from which (a) and (b) can be read off.

For (c), let $\left|h\right|=r=\tfrac{1}{10}$. By the triangle inequality and $\sum_{k=2}^{7}r^k<\frac{r^2}{1-r}=\frac{1}{90}$, (a) and (b) give
\[
\left|T_8\left(y_j+h\right)-c_{j,1}h\right|\le\left|c_{j,0}\right|+\sum_{k=2}^{7}\left|c_{j,k}\right|r^k<
\begin{cases}
\tfrac{1}{5}+\tfrac{2100}{90}<24, & j=1,\\[2pt]
\tfrac{3}{10}+\tfrac{110}{90}<2, & j=2,
\end{cases}
\]
while $\left|c_{1,1}h\right|>120$ and $\left|c_{2,1}h\right|>7$. Since $24+1<120$ and $2+1<7$, \eqref{eq:pellet} follows.
\end{proof}

\begin{table}[H]
\centering
\begin{tabular}{@{}r@{\qquad}rr@{\qquad}rr@{}}
\toprule
$k$ & $c_{1,k}$ & $\left|c_{1,k}\right|$ & $c_{2,k}$ & $\left|c_{2,k}\right|$\\
\midrule
0 & $-0.1696-0.0312i$ & $0.1724$ & $-0.2815-0.0392i$ & $0.2843$\\
1 & $-1139.43+423.32i$ & $1215.52$ & $-25.91-65.26i$ & $70.22$\\
2 & $-2001.06-563.58i$ & $2078.91$ & $76.01-76.94i$ & $108.15$\\
3 & $-929.14-1221.32i$ & $1534.58$ & $63.06+32.65i$ & $71.01$\\
4 & $-12.69-628.19i$ & $628.31$ & $-23.62+23.88i$ & $33.59$\\
5 & $80.02-125.66i$ & $148.97$ & $-12.93-9.46i$ & $16.02$\\
6 & $16.92-8.67i$ & $19.01$ & $2.91-3.78i$ & $4.78$\\
7 & $1$ & $1$ & $1$ & $1$\\
\bottomrule
\end{tabular}
\caption{The Taylor coefficients $c_{j,k}$ of $T_8$ at $y_1=6.2737-1.2381i$ and $y_2=4.2735-0.5407i$, rounded.}
\label{tab:taylor}
\end{table}

\begin{theorem}\label{thm:four}
For every $m\ge7$, the polynomial $T_m$ has at least four non-real zeros, counted with multiplicity. More precisely, $T_m$ has exactly one simple zero in each of the two discs $\left|x-\left(m-\zeta_j\right)\right|<\tfrac{1}{10}$, $j=1,2$, and the conjugates of these two zeros are also zeros of $T_m$.
\end{theorem}

\begin{proof}
Fix $m\ge7$ and $j\in\left\{1,2\right\}$, write $B_j:=B\left(y_j;r\right)$, and for $s\ge0$, consider the product $\pi_s\left(y\right):=y\left(y+1\right)\cdots\left(y+s-1\right)$ with $\pi_0:=1$. Every $y\in\overline{B_j}$ satisfies
\[
\operatorname{Re}\left(y\right)\ge8-\operatorname{Re}\left(\zeta_j\right)-r\ge 8-3.8265>4.
\]
On the half-plane $\Omega:=\left\{y:\operatorname{Re}\left(y\right)>1\right\}$, define
\[
G_m\left(y\right):=\frac{T_m\left(y+m-8\right)}{\pi_{m-8}\left(y\right)}\text{ if }m\ge8\quad\text{and}\quad  G_7\left(y\right):=\left(y-1\right)T_7\left(y-1\right).
\]
We claim that $G_m=T_8+E_m$ on $\Omega$, where
\[
E_7:=-1,\qquad E_8:=0,\qquad E_m\left(y\right):=\sum_{s=1}^{m-8}\frac{1}{\pi_s\left(y\right)}\text{ for all }m\ge 9.
\]
For $m=7$, this is the second identity in \eqref{eq:Trec} with $m=8$ and $x=y$. For $m\ge8$, apply \eqref{eq:Tsplit} with $k=m-8$ at the point $x=y+m-8$, which gives
\[
T_m\left(x\right)=T_{m-8}\left(x\right)+\left(x-1\right)_{m-8}T_8\left(y\right).
\]
Here $\left(x-1\right)_{m-8}=\left(y+m-9\right)\left(y+m-10\right)\cdots y=\pi_{m-8}\left(y\right)$, and similarly $\left(x-1\right)_{i}=\pi_{m-8}\left(y\right)/\pi_{m-8-i}\left(y\right)$ for $0\le i\le m-9$. Dividing by $\pi_{m-8}\left(y\right)$ and putting $s=m-8-i$ proves the claim.

Next, $\left|E_m\right|\le1$ on $\overline{B_j}$. This is clear for $m=7,8$. For $m\ge9$ and $y\in\overline{B_j}$, we have $\left|y+l\right|\ge\operatorname{Re}\left(y\right)+l>4+l$, so $\left|\pi_s\left(y\right)\right|>4\cdot5^{s-1}$ and
\[
\left|E_m\left(y\right)\right|<\sum_{s=1}^{\infty}\frac{1}{4\cdot5^{s-1}}=\frac{5}{16}<1.
\]
Now let $f\left(y\right):=c_{j,1}\left(y-y_j\right)$. Both $f$ and $G_m$ are holomorphic on $\Omega$, which contains $\overline{B_j}$. For $\left|y-y_j\right|=r$, write $h:=y-y_j$. Then, \eqref{eq:pellet} gives
\[
\left|G_m\left(y\right)-f\left(y\right)\right|\le\left|T_8\left(y_j+h\right)-c_{j,1}h\right|+\left|E_m\left(y\right)\right|<\left|c_{j,1}h\right|=\left|f\left(y\right)\right|.
\]
By Theorem \ref{thm:rouche}, $G_m$ has exactly one zero in $B_j$, counted with multiplicity, like $f$. The factor $\pi_{m-8}$ (for $m\ge8$), respectively $y-1$ (for $m=7$), has no zeros in $\Omega$, so $y\mapsto x=y+m-8$ maps the zeros of $G_m$ in $B_j$, with their multiplicities, onto the zeros of $T_m$ in $B\left(m-\zeta_j;r\right)$. Hence, $T_m$ has exactly one zero $x_{m,j}$ in the disc of radius $r$ about $m-\zeta_j$, and it is simple. Its imaginary part is less than $-\left(\Imy \zeta_j-r\right)<0$, so $x_{m,j}$ is non-real, the two zeros are distinct because $\left|\zeta_1-\zeta_2\right|>2r$, and $\overline{x_{m,j}}$ is a zero as well since $T_m$ has real coefficients.
\end{proof}

\subsection{The exact zero count of $T_m$}\label{sec:main}

\begin{proof}[Proof of Theorem \ref{thm:main}]
Let $m\ge7$. Theorem \ref{thm:real-count} produces $m-5$ distinct real zeros of $T_m$, and Theorem \ref{thm:four} produces four non-real ones, counted with multiplicity. As $\deg T_m=m-1=\left(m-5\right)+4$, these zeros exhaust all zeros of $T_m$ and each of them is simple. In particular, there are exactly $m-5$ real zeros, exactly four non-real zeros, and the real zeros are the ones located in Theorem \ref{thm:real-count}: one in each half of $\left(m-2n,m-2n+1\right)$ with $3\le n\le \frac{m-1}{2}$, and one in $\left(0,1\right)$ if $m$ is even, with no others, which is (a), (b) and (c). Part (d) is Theorem \ref{thm:four}: the centers in Theorem \ref{thm:main}(d) are exactly $\zeta_j^{+}=\zeta_j$ and $\zeta_j^{-}=\overline{\zeta_j}$, the disc of radius $\tfrac{1}{10}$ about $m-\overline{\zeta_j}$ is the conjugate of the disc about $m-\zeta_j$, and the four zeros so obtained are all of the non-real zeros.

For $m=5,6$, parts (a) and (d) are vacuous, and we argue directly with
\[
T_5\left(x\right)=x^4-9x^3+30x^2-41x+20\quad\text{and}\quad T_6\left(x\right)=x^5-14x^4+76x^3-195x^2+233x-100.
\]
The identity
\[
T_5\left(x\right)=\left(x^2-\tfrac{9}{2}x+4\right)^2+\tfrac{1}{4}\left(7x^2-20x+16\right),
\]
in which $7x^2-20x+16$ has discriminant $-48<0$, shows that $T_5>0$ on $\mathbb{R}$, so $T_5$ has no real zeros. For $T_6$, \eqref{eq:Trec} gives $T_6\left(x\right)=1+\left(x-1\right)T_5\left(x-1\right)$. If $x\ge1$, then $T_6\left(x\right)\ge1$. If $x<1$, put $y:=x-1<0$. Then, $T_6'\left(x\right)=T_5\left(y\right)+yT_5'\left(y\right)>0$, because $T_5\left(y\right)>0$ and $T_5'\left(y\right)=4y^3-27y^2+60y-41<0$. Hence, $T_6$ is strictly increasing on $\left(-\infty,1\right)$, and since $T_6\left(0\right)=-100<0<1=T_6\left(1\right)$, it has exactly one real zero, which lies in $\left(0,1\right)$ and is simple. Finally, the discriminants of $T_5$ and $T_6$ are $2057$ and $3277181$, which are non-zero, so all zeros are simple. Thus $T_5$ and $T_6$ have exactly $m-5=0$ and $1$ real zeros respectively, and exactly four non-real zeros each, which proves (b) and (c) for $m=5,6$.
\end{proof}

Theorem \ref{thm:main} settles the count for the row polynomials of OEIS \seqnum{A176663} as well.

Finally, for even \(m \ge 6\), we can determine the asymptotic location of the unique zero \(\xi_m \in (0,1)\). 

\begin{proposition}
    For even \(m \ge 6\), the unique zero \(\xi_m \in (0,1)\) of \(T_m\) satisfies 
    \[\xi_m = 1 - \frac{1}{(m-2)!} \left(1 + \frac{1}{m-2} + O \left(\frac{1}{m^2}\right)\right), \ m \to \infty, \ m \ \text{even}.\]
    That is, \(\xi_m\) approaches \(1\).
\end{proposition}

\begin{proof}
    Let \(\xi_m = 1 - \varepsilon_m, \varepsilon_m \in (0,1)\). Since \(T_m(x) = 1 + (x-1)T_{m-1} (x-1)\) from the second identity in \eqref{eq:Trec}, we have \(0 = T_m(1- \varepsilon_m) = 1 - \varepsilon_mT_{m-1}(-\varepsilon_m)\), which implies that \(\varepsilon_m = \frac{1}{T_{m-1}(-\varepsilon_m)}\). Since \(m-2\) is even, 
    \[T_{m-1}(-\varepsilon) = \sum_{j=0}^{m-2} (-1)^j b_j (\varepsilon), \ b_j(\varepsilon) := \prod_{i=1}^j (i + \varepsilon).\]
    For \(\varepsilon \in (0,1)\), \(b_j(\varepsilon)\) is strictly increasing, so 
    \[T_{m-1}(-\varepsilon) > b_{m-2}(\varepsilon) - b_{m-3}(\varepsilon) = \left(1 - \frac{1}{m-2 + \varepsilon}\right) b_{m-2}(\varepsilon) > \left(1 - \frac{1}{m-2}\right)(m-2)! = (m-3)(m-3)!.\]
    Thus, \(0 < \varepsilon_m < \frac{1}{(m-3)(m-3)!}\). Now, for every \(1 \le j \le m-2\), 
    \[1 \le \frac{b_j(\varepsilon_m)}{j!} = \prod_{i=1}^j \left(1 + \frac{\varepsilon_m}{i}\right) \le \exp(\varepsilon_m H_j) = 1 + O\left(\frac{\log m}{(m-3)(m-3)!}\right),\]
    where \(H_j := \sum_{i=1}^j \frac{1}{i} = O(\log m)\). Thus, 
    \[T_{m-1}(-\varepsilon_m) = T_{m-1}(0) + O\left(\frac{m \log m}{(m-3)(m-3)!} \cdot (m-2)!\right) = T_{m-1}(0) + O(m \log m).\]
    Since \(T_{m-1}(0) = \sum_{j=0}^{m-2} (-1)^j j! = (m-2)! - (m-3)! + O((m-4)!) = (m-2)! (1 - \frac{1}{m-2} +  O(m^{-2}))\), taking reciprocals gives \(\varepsilon_m = \frac{1}{(m-2)! }(1 + \frac{1}{m-2} + O(m^{-2}))\). 
\end{proof}

\subsection*{Use of AI tools}
In preparing the final version of this paper, in December 2026, the authors used Claude (model Claude Opus 5.5, Anthropic) as an assistant. It read the manuscript for typographical, grammatical and mathematical errors. It also identified gaps in an earlier version of the paper that have since been corrected. The authors have checked every argument and computation in the paper and take full responsibility for its content.

\bibliographystyle{alpha}
\bibliography{nat.bib}

\end{document}